\documentclass{amsart}
\usepackage{amsmath}

\usepackage{lmodern,amssymb}
\usepackage{microtype}
\usepackage{enumitem}
\usepackage{mathrsfs}
\usepackage{array,float,placeins,needspace}
\usepackage{xcolor,tikz}
\usetikzlibrary{arrows.meta,decorations.pathreplacing,shapes.geometric}
\usepackage[colorlinks=true,linkcolor=blue!55!black,citecolor=green!35!black]{hyperref}

\newtheorem{theorem}{Theorem}[section]
\newtheorem{maintheorem}{Theorem}

\newtheorem{proposition}[theorem]{Proposition}
\newtheorem{lemma}[theorem]{Lemma}
\newtheorem{corollary}[theorem]{Corollary}
\theoremstyle{definition}
\newtheorem{definition}[theorem]{Definition}
\newtheorem{assumption}[theorem]{Assumption}
\newtheorem{convention}[theorem]{Convention}
\newtheorem{example}[theorem]{Example}
\theoremstyle{remark}
\newtheorem{remark}[theorem]{Remark}
\numberwithin{equation}{section}
\newcommand{\R}{\mathbb R}
\newcommand{\Hb}{\mathrm{H}_{\mathrm b}}
\newcommand{\EHb}{\mathrm{EH}_{\mathrm b}}
\newcommand{\rHb}{\overline{\mathrm{H}}_{\mathrm b}}
\newcommand{\rEHb}{\overline{\mathrm{EH}}_{\mathrm b}}
\newcommand{\Map}{\operatorname{Map}}
\newcommand{\Stab}{\operatorname{Stab}}
\newcommand{\Fix}{\operatorname{Fix}}
\newcommand{\res}{\operatorname{res}}
\newcommand{\QZ}{\mathrm{QZ}}
\newcommand{\Z}{\mathbb Z}
\newcommand{\Nz}{\mathrm N}
\newcommand{\PMap}{\operatorname{PMap}}
\newcommand{\diam}{\operatorname{diam}}
\newcommand{\dist}{\operatorname{dist}}
\newcommand{\Calt}{\mathrm C_{\mathrm{alt}}}
\newcommand{\cB}{\mathcal B}
\newcommand{\cE}{\mathcal E}
\newcommand{\Hset}{H}
\newcommand{\Heff}{\Gamma}
\newcommand{\heff}{\gamma}

\title[Higher bounded cohomology of big mapping class groups]
  {Higher bounded cohomology of big mapping class groups and braided Thompson groups}

\author{Mitsuaki Kimura}
\address{Department of Mathematics, Osaka Dental University, Japan}
\email{kimura-m@cc.osaka-dent.ac.jp} 

\date{}

\begin{document}
\begin{abstract}
Frigerio, Pozzetti, and Sisto proved that every acylindrically hyperbolic group has infinite-dimensional third bounded cohomology with real coefficients. Some groups outside this class are known to have infinite-dimensional second bounded cohomology. We show that, among these groups, certain big mapping class groups and a family of braided Thompson groups also have infinite-dimensional third bounded cohomology.
\end{abstract}
\maketitle
\raggedbottom

\section{Introduction}\label{sec:intro}
\subsection{Bounded cohomology beyond acylindrical hyperbolicity}
\label{sec:intro-plane}

Since Gromov's seminal work~\cite{Gromov82}, bounded cohomology has been extensively studied in several areas of mathematics. 
Throughout this paper, we use trivial real coefficients.
The contrast between amenability and hyperbolicity illustrated in Bridson's ``universe of finitely presented groups''~\cite[Figure~1]{Bri06} also appears in bounded cohomology.
The bounded cohomology of amenable groups vanishes in every positive degree (see, for example, \cite[Corollary~3.7]{Fri17}).
Epstein and Fujiwara~\cite{EF97} used the geometry of Cayley graphs to show that non-elementary hyperbolic groups have infinite-dimensional second bounded cohomology.

Bestvina and Fujiwara~\cite{BF02} generalized this result so that it also applies to actions of mapping class groups on curve graphs. They introduced weak proper discontinuity (WPD) and showed that groups admitting a non-elementary WPD action on a hyperbolic graph have infinite-dimensional second bounded cohomology.
Osin showed that admitting such an action is equivalent to admitting a non-elementary acylindrical action on a Gromov-hyperbolic space. Groups with these equivalent properties are called \emph{acylindrically hyperbolic}~\cite[Theorem~1.2 and Definition~1.3]{Osi16}.
Thus every acylindrically hyperbolic group has infinite-dimensional second bounded cohomology. 

Bestvina and Fujiwara's criterion~\cite[Theorem~1]{BF02} also applies beyond the class of acylindrically hyperbolic groups. Let $C\subset\R^2$ be a Cantor set and put $S=\R^2\setminus C$. For this surface, the ray graph is a hyperbolic counterpart of the curve graph. Let $\Map(S)$ denote the full orientation-preserving mapping class group of $S$ (see Aramayona and Vlamis~\cite[Section~2]{AV20} for background on infinite-type surfaces and their mapping class groups, often called \emph{big mapping class groups}).
Bavard~\cite[Th\'eor\`eme~4.8]{Bavard16} applied this criterion to the action of $\Map(S)$ on the ray graph and proved that $\Map(S)$ has infinite-dimensional second bounded cohomology.
Using $\Map(S)$, Fournier-Facio, Lodha, and Zaremsky~\cite[Theorem~1.1 and its proof in Section~4.2]{FFLZ24} showed that each of the four braided Thompson groups $\mathrm{bP}\leq\mathrm{bF}\leq\mathrm{bV}\leq\mathrm{rV}$ (Section~\ref{sec:braided}) has infinite-dimensional second bounded cohomology. Their argument gives the same conclusion for every subgroup of $\mathrm{rV}$ containing $\mathrm{bP}$ (see also Remark~\ref{rem:braided-degree-two}).

In degree three, Soma~\cite{Soma97} proved that non-abelian free groups have infinite-dimensional bounded cohomology.
Frigerio, Pozzetti, and Sisto~\cite[Corollary~1.3]{FPS15} extended this result to all acylindrically hyperbolic groups.
Neither $\Map(S)$ nor any group $G$ with $\mathrm{bP}\leq G\leq\mathrm{rV}$ is acylindrically hyperbolic (see~\cite{BG18} for $\Map(S)$ and the end of Section~\ref{sec:braided} for the intermediate groups).
The following two theorems establish infinite-dimensionality in degree three for these groups.

\begin{maintheorem}[The plane minus a Cantor set]\label{thm:intro-plane}
Let $C\subset\R^2$ be a Cantor set. Then the full orientation-preserving mapping class group $\Map(\R^2\setminus C)$ has infinite-dimensional third bounded cohomology. More precisely,
\[
  \dim_\R\rEHb^3\bigl(\Map(\R^2\setminus C)\bigr)\geq 2^{\aleph_0}.
\]
\end{maintheorem}

\begin{maintheorem}[Subgroups of $\mathrm{rV}$ containing $\mathrm{bP}$]
\label{thm:intro-braided}
Every group $G$ with $\mathrm{bP}\leq G\leq\mathrm{rV}$ has infinite-dimensional third bounded cohomology. More precisely,
\[
  \dim_\R\rEHb^3(G)=2^{\aleph_0}.
\]
\end{maintheorem}

Here $\rEHb^3$ denotes reduced exact bounded cohomology in degree three.
In both theorems, the lower bound $2^{\aleph_0}$ also holds for the dimensions of $\Hb^3$, $\EHb^3$, and $\rHb^3$ (Section~\ref{sec:prelim-cohomology}).
In Theorem~\ref{thm:intro-braided}, countability of the intermediate groups gives an upper bound matching this lower bound (Section~\ref{sec:abstract-coho}).

\subsection{Extension from effective stabilizers}
The proofs of Theorems~\ref{thm:intro-plane} and~\ref{thm:intro-braided} adapt the method of Frigerio, Pozzetti, and Sisto for extending quasi-cocycles from hyperbolically embedded subgroups.
By Osin's characterization~\cite[Theorem~1.2]{Osi16}, a group $G$ is acylindrically hyperbolic if and only if it contains a proper infinite hyperbolically embedded subgroup. Let $H\leq G$ be hyperbolically embedded. The extension and restriction results in~\cite[Theorem~5.2 and Corollary~1.2]{FPS15}, stated there for normed $\R[G]$-modules, take the following form for trivial real coefficients (see Section~\ref{sec:prelim-cohomology} for notation).
\begin{enumerate}[label=\textup{(\roman*)}]
\item For every $n\geq1$ there is a linear extension operator
  \[
     \Theta_{\mathrm{FPS}}^n\colon\QZ_{\mathrm{alt}}^n(H)^H
        \longrightarrow\QZ_{\mathrm{alt}}^n(G)^G
  \]
  such that $\res_H(\Theta_{\mathrm{FPS}}^n\varphi)-\varphi$ is bounded for every $\varphi\in\QZ_{\mathrm{alt}}^n(H)^H$.
\item For every $n\geq2$, restriction induces a surjection $\EHb^n(G)\twoheadrightarrow\EHb^n(H)$.
\end{enumerate}
If $L\leq H$ is a free subgroup for which restriction $\EHb^n(H)\to\EHb^n(L)$ is surjective for every $n\geq2$, then \textup{(ii)} gives surjectivity of $\EHb^n(G)\to\EHb^n(L)$ in all these degrees. Writing $\res_B^A$ for restriction along $B\leq A$, we have
\begin{equation}
\label{eq:restriction-composition}
  \res_L^G=\res_L^{G'}\circ\res_{G'}^G
  \qquad(L\leq G'\leq G).
\end{equation}
Thus $\EHb^n(G')\to\EHb^n(L)$ is surjective for every $L\leq G'\leq G$ and every $n\geq2$. The same identity holds on bounded cohomology and on both reduced versions.

Theorem~\ref{thm:intro-principle} gives the analogues of the extension and restriction statements in \textup{(i)} and \textup{(ii)} using effective stabilizers. Corollary~\ref{cor:intro-free-restriction} gives the analogous surjectivity statement for restriction from intermediate groups to a free subgroup obtained by lifting a basis.

For a group acting isometrically on a hyperbolic space, the criterion of Dahmani, Guirardel, and Osin~\cite[Theorem~4.42]{DGO17} gives a hyperbolic embedding for a subgroup whose action is proper and whose orbit is quasiconvex and geometrically separated. In the action used for Theorem~\ref{thm:intro-plane}, the orbit $Y$ has infinite pointwise stabilizer $N=\Fix_G(Y)$, so its setwise stabilizer $H=\Stab_G(Y)$ cannot act properly on $Y$. We require the \emph{effective stabilizer} $\Gamma=H/N$ to act properly on $Y$ and extend quasi-cocycles $\varphi$ from $\Gamma$ to $G$. Remark~\ref{rem:dgo-comparison} explains why this criterion applies under our hypotheses when $N$ is finite.

\begin{theorem}[Extension and restriction from effective stabilizers]
\label{thm:intro-principle}
Let $G$ act by isometries on a geodesic hyperbolic space $X$, and let $Y\subset X$ be nonempty. Set $H=\Stab_G(Y)$, $N=\Fix_G(Y)$, and $\Gamma=H/N$. Let $\rho\colon H\to\Gamma$ be the quotient map. Assume the following geometric conditions \textup{(}see Assumption~\textup{\ref{def:geometric-datum})}.
\begin{enumerate}[label=\textup{(\alph*)}]
\item $\Gamma$ acts properly and transitively on $Y$.
\item The family of translates $G\cdot Y$ is uniformly quasiconvex and geometrically separated.
\end{enumerate}
Then $\Gamma$ is a finitely generated hyperbolic group, and the following assertions hold.
\begin{enumerate}[label=\textup{(\roman*)}]
\item For every $n\geq1$ there is a linear extension operator
  \[
     \Theta^n\colon\QZ_{\mathrm{alt}}^n(\Gamma)^\Gamma
        \longrightarrow\QZ_{\mathrm{alt}}^n(G)^G
  \]
  such that $\res_H(\Theta^n\varphi)-\rho^*\varphi$ is bounded for every $\varphi\in\QZ_{\mathrm{alt}}^n(\Gamma)^\Gamma$.
\item For every $n\geq2$,
  \[
    \rho^*\EHb^n(\Gamma)\subseteq\res_H\EHb^n(G).
  \]
  In particular, if $N$ is finite, then $\res_H\colon\EHb^n(G)\to\EHb^n(H)$ is surjective.
\end{enumerate}
\end{theorem}

\begin{corollary}[Restriction to lifts of free subgroups]
\label{cor:intro-free-restriction}
Under the hypotheses of Theorem~\textup{\ref{thm:intro-principle}}, let $L\leq\Gamma$ be a free subgroup such that restriction $\EHb^n(\Gamma)\to\EHb^n(L)$ is surjective for every $n\geq2$. Any lifts to $H$ of a free basis of $L$ generate a subgroup $F$ for which $\rho|_F\colon F\to L$ is an isomorphism. For every $F\leq G'\leq G$ and every $n\geq2$, restriction induces a surjection $\EHb^n(G')\twoheadrightarrow\EHb^n(F)$.

One may take $L=\Gamma$ when $\Gamma$ is free, and $L\cong F_2$ when $\Gamma$ is non-elementary.
\end{corollary}

To construct the extension in Theorem~\ref{thm:intro-principle}, we index the translates $gY$ by $gH\in G/H$ and project tuples onto these translates. We transport the input cochain from $\Gamma$ to each translate, truncate it on small simplices, and sum its values on the averaged projections (Sections~\ref{sec:geometric} and~\ref{sec:extension}).

Throughout the paper, ambient surfaces are second countable, connected, orientable, and without boundary. Subsurfaces may have boundary, and mapping classes may permute ends. A connected finite-type subsurface $K$ of an infinite-type surface $S$ is \emph{nondisplaceable} if $f(K)\cap K\ne\varnothing$ for every homeomorphism $f$ of $S$. In the hyperbolic space of Horbez, Qing, and Rafi~\cite{HQR22}, we construct a quasiconvex orbit with geometrically separated translates and effective stabilizer isomorphic to $F_2$ (Section~\ref{sec:mcg}). Corollary~\ref{cor:intro-free-restriction} then applies with $L=\Gamma$. The generators are pure on the capped subsurface, allowing us to choose lifts supported on a common finite-type subsurface of $S$.

\begin{theorem}[Big mapping class groups]\label{thm:intro-mcg}
Let $S$ be a connected orientable surface of infinite type containing a connected nondisplaceable subsurface of finite type, and put $G=\Map(S)$. There is a subgroup $F<G$ isomorphic to $F_2$ whose elements are all supported on a common finite-type subsurface. For every intermediate group $F\leq G'\leq G$ and every $n\geq2$, restriction induces surjections
\[
\begin{gathered}
  \EHb^n(G')\twoheadrightarrow\EHb^n(F),\qquad
  \Hb^n(G')\twoheadrightarrow\Hb^n(F),\\
  \rEHb^n(G')\twoheadrightarrow\rEHb^n(F),\qquad
  \rHb^n(G')\twoheadrightarrow\rHb^n(F).
\end{gathered}
\]
In particular, $\dim_\R\rEHb^3(G)\geq 2^{\aleph_0}$.
\end{theorem}

The theorem applies to every infinite-type surface of finite positive genus, since it contains a compact connected subsurface of the same genus and any such subsurface is nondisplaceable~\cite[Example~2.4]{MR23}.
Horbez, Qing, and Rafi~\cite[Corollary~2]{HQR22} proved that the bounded cohomology of $\Map(S)$ is infinite-dimensional in degree two, and Theorem~\ref{thm:intro-mcg} extends this conclusion to degree three.

For Theorem~\ref{thm:intro-plane}, we apply Theorem~\ref{thm:intro-mcg} to the plane minus a Cantor set using a finite-type subsurface that contains a neighborhood of the unique isolated end and is therefore nondisplaceable (Section~\ref{sec:cantor}). For Theorem~\ref{thm:intro-braided}, we lift a free basis of the effective stabilizer to pure braids generating $F\leq\mathrm{bP}$, use Theorem~\ref{thm:mcg-lifts} to extend classes from the isomorphic image $q(F)$ to $\Map(\R^2\setminus C)$, and pull them back along the mapping class realization $q$ to obtain surjectivity of restriction to the same $F$ for every $\mathrm{bP}\leq G\leq\mathrm{rV}$ (Section~\ref{sec:braided}).

For groups admitting an acylindrically hyperbolic quotient, infinite-dimensionality in degree three follows readily from~\cite{FPS15}.
In Appendix~\ref{sec:quotient-comparison}, we ask which of the groups considered here admit such a quotient.
Let $S_g$ be a closed orientable surface of genus $g\geq1$ and let $C$ be a Cantor set in the interior of a disk in $S_g$. For $\Map(S_g\setminus C)$, both Theorem~\ref{thm:intro-mcg} and Corollary~\ref{cor:quotient-pullback} give infinite-dimensional third bounded cohomology (Example~\ref{ex:filling-cantor}). The corollary also applies to $\mathrm{bP}$. The group $\Map(\R^2\setminus C)$ in Theorem~\ref{thm:intro-plane} (Proposition~\ref{prop:cantor-no-ah-quotient}) and the groups $\mathrm{bF}$, $\mathrm{bV}$, and $\mathrm{rV}$ (Corollary~\ref{cor:standard-braided-no-ah-quotients}) admit no acylindrically hyperbolic quotients, so Corollary~\ref{cor:quotient-pullback} does not apply to them.

\section{Preliminaries}
\label{sec:prelim}

\subsection{Quasi-cocycles and bounded cohomology}
\label{sec:prelim-cohomology}

Unless otherwise stated, we regard all groups as discrete.
A \emph{homogeneous $n$-cochain} on a group $G$ is a function $\varphi\colon G^{n+1}\to\R$. Let $\Calt^n(G)^G$ denote the space of alternating homogeneous $n$-cochains invariant under simultaneous left translation, and let $\mathrm C_{b,\mathrm{alt}}^n(G)^G$ denote its subspace of bounded cochains. The coboundary operator $\delta$ is given by
\[
  (\delta\varphi)(g_0,\ldots,g_{n+1})
  =\sum_{i=0}^{n+1}(-1)^i
    \varphi(g_0,\ldots,\widehat{g_i},\ldots,g_{n+1}).
\]
An $n$-cochain $\varphi$ is an \emph{$n$-quasi-cocycle} if $\delta\varphi$ is bounded. The \emph{defect} of $\varphi$ is $D(\varphi)=\|\delta\varphi\|_\infty$. In Theorem~\ref{thm:intro-principle}, we use the space of quasi-cocycles
\[
  \QZ_{\mathrm{alt}}^n(G)^G
  =\{\varphi\in\Calt^n(G)^G:\|\delta\varphi\|_\infty<\infty\}.
\]

An equivariant cochain homotopy between the standard alternation map and the identity can be chosen to preserve bounded cochains~\cite[Section~2.1]{FPS15}. Consequently, $\Calt^\bullet(G)^G$ computes ordinary cohomology $\mathrm H^n(G)$, and $\mathrm C_{b,\mathrm{alt}}^\bullet(G)^G$ computes bounded cohomology $\Hb^n(G)$. The inclusion of the bounded complex induces the comparison map $\Hb^n(G)\to\mathrm H^n(G)$, whose kernel $\EHb^n(G)$ is the \emph{exact bounded cohomology} of $G$.

Fix $n\geq2$. The class $[b]_{\mathrm b}$ of a bounded cocycle $b$ lies in the kernel of the comparison map precisely when $b$ is a coboundary in the ordinary complex. If $b=\delta\varphi$ for some $\varphi\in\Calt^{n-1}(G)^G$, then $\varphi$ is a quasi-cocycle because $b$ is bounded. Thus $\EHb^n(G)$ consists precisely of the classes $[\delta\varphi]_{\mathrm b}$ with $\varphi\in\QZ_{\mathrm{alt}}^{n-1}(G)^G$.

\Needspace{4\baselineskip}
The seminorm of a class in $\Hb^n(G)$ is the infimum of $\|b\|_\infty$ over the bounded cocycles $b$ representing the class. Let $\Nz^n(G)$ denote the subspace of classes of seminorm zero. By~\cite[Lemma~1.2]{FFPS19}, $\Nz^n(G)\subseteq\EHb^n(G)$. We may therefore define
\[
  \rHb^n(G)=\Hb^n(G)/\Nz^n(G),\qquad
  \rEHb^n(G)=\EHb^n(G)/\Nz^n(G).
\]
We call $\rHb^n(G)$ the \emph{reduced bounded cohomology} and $\rEHb^n(G)$ the \emph{reduced exact bounded cohomology}. The space $\rEHb^n(G)$ is a quotient of $\EHb^n(G)$ and a subspace of $\rHb^n(G)$. A lower bound for $\dim_\R\rEHb^n(G)$ is therefore also a lower bound for the dimensions of $\EHb^n(G)$, $\Hb^n(G)$, and $\rHb^n(G)$. Restriction does not increase the seminorm and hence descends to the reduced spaces. 
In particular, a surjective restriction map $\EHb^n(G)\to\EHb^n(F)$ induces a surjective map $\rEHb^n(G)\to\rEHb^n(F)$.

\subsection{Quasiconvexity and geometric separation}
\label{sec:prelim-hyperbolic}

A geodesic metric space is \emph{$\delta$-hyperbolic} if every geodesic triangle is $\delta$-slim, that is, if each side lies in the $\delta$-neighborhood of the union of the other two sides. A \emph{geodesic hyperbolic space} is a geodesic metric space that is $\delta$-hyperbolic for some $\delta>0$. We take $\delta>0$ throughout. When applying a result stated with a different convention for hyperbolicity, we choose $\delta$ to satisfy both conventions~\cite[Chapter~III.H, Section~1]{BH99}.

An isometric action on a hyperbolic space is \emph{non-elementary} if an orbit has at least three accumulation points in the Gromov boundary~\cite[Section~3]{Osi16}.
A hyperbolic group is non-elementary if its natural action on the Cayley graph with respect to a finite generating set is non-elementary. Equivalently, the group has no cyclic subgroup of finite index.

A subset $Y\subset X$ is \emph{$\kappa$-quasiconvex} if every geodesic segment joining two points of $Y$ stays within the $\kappa$-neighborhood of $Y$. A family of subsets is \emph{uniformly quasiconvex} if a single quasiconvexity constant works for all members. For $A,B\subset X$ and $R\geq0$, define the \emph{$R$-overlap} of $A$ and $B$ by
\[
  \Delta_R^X(A,B)=\diam_X\bigl(N_R(A)\cap N_R(B)\bigr),
\]
where $N_R(A)=\{x\in X:\dist(x,A)\leq R\}$.

For uniformly quasiconvex families we adapt the definition of geometric separation for subgroups given by Dahmani, Guirardel, and Osin~\cite[Definition~4.40]{DGO17}.

\begin{definition}[Geometric separation]
\label{def:geom-sep}
Let $X$ be a geodesic $\delta$-hyperbolic space and let $\mathscr F$ be a uniformly $\kappa$-quasiconvex family of subsets of $X$. We call $\mathscr F$ \emph{geometrically separated} if there are constants $R_0\geq\kappa+2\delta$ and $M_0<\infty$ such that $\Delta_{R_0}^X(Y,Z)\leq M_0$ for all distinct $Y,Z\in\mathscr F$.
\end{definition}

\begin{lemma}[Overlap bounds at every radius]
\label{lem:all-scales}
Let $\mathscr F$ be geometrically separated with constants $R_0,M_0$ as in Definition~\textup{\ref{def:geom-sep}}.
For every $R\geq0$ and all distinct $Y,Z\in\mathscr F$,
\[
  \Delta_R^X(Y,Z)\leq M_0+2R+4\delta.
\]
\end{lemma}

\begin{proof}
Fix $x,x'\in N_R(Y)\cap N_R(Z)$ and $\varepsilon>0$. Choose $y,y'\in Y$ with $d_X(x,y)<R+\varepsilon$ and $d_X(x',y')<R+\varepsilon$.
Let $I$ be the part of $[x,x']$ at distance at least $R+2\delta+\varepsilon$ from both endpoints.
By $2\delta$-slimness of the geodesic quadrilateral $xyy'x'$, $I$ lies within $2\delta$ of $[y,y']$, and hence in $N_{\kappa+2\delta}(Y)$ by $\kappa$-quasiconvexity of $Y$.
The same argument gives $I\subset N_{\kappa+2\delta}(Z)$. Since $R_0\geq\kappa+2\delta$, $I$ has length at most $M_0$.
Thus $d_X(x,x')\leq M_0+2(R+2\delta+\varepsilon)$, and we let $\varepsilon\downarrow0$.
\end{proof}

Suppose $G$ acts isometrically on $X$ and $Y=\Hset y_*$ is a quasiconvex orbit of $\Hset=\Stab_G(Y)$. For $g\notin\Hset$ and $R\geq0$, we have
\begin{equation}
\label{eq:one-sided-separation}
  \diam_X\bigl(Y\cap N_R(gY)\bigr)
  \leq \Delta_R^X(Y,gY)
  \leq \diam_X\bigl(Y\cap N_{2R+1}(gY)\bigr)+2R+2.
\end{equation}
For the upper bound, each point of $N_R(Y)\cap N_R(gY)$ lies within $R+1$ of a point of $Y\cap N_{2R+1}(gY)$. By equivariance and Lemma~\ref{lem:all-scales}, $G\cdot Y$ is geometrically separated if and only if, for each $R>0$, $\diam_X(Y\cap N_R(gY))$ is bounded uniformly over $g\notin\Hset$. This is the geometric separation condition for $\Hset$ in~\cite[Definition~4.40 and Remark~4.41]{DGO17}.

\Needspace{8\baselineskip}
\section{Orbit families and projection axioms}
\label{sec:geometric}

We first obtain projections for a geometrically separated family. In Section~\ref{sec:geometric-data} we apply them to the family $G\cdot Y$ of orbit translates in Theorem~\ref{thm:intro-principle}.

\subsection{Strong projections for geometrically separated families}
\label{sec:strong-projections}

For nonempty bounded projection sets $\pi_U(V)\subset U$ for distinct members $U,V$ of a family $\mathscr F$ in $X$, define the \emph{projection distance}~\cite{BBF15} by
\[
  d_U(V,W)=\diam_X\bigl(\pi_U(V)\cup\pi_U(W)\bigr)
  \qquad(V,W\in\mathscr F\setminus\{U\}).
\]
This allows $V=W$. The projection distance is symmetric in $V,W$ and satisfies the triangle inequality.

\begin{lemma}[Strong projections]
\label{lem:forcing}
Let $\mathscr F$ be a uniformly quasiconvex, geometrically separated family of nonempty subsets of a geodesic hyperbolic space $X$. There are a constant $D>0$ and nonempty projection sets $\pi_U(V)\subset U$ for distinct $U,V\in\mathscr F$ with the following properties.
\begin{enumerate}[label=\textup{(\roman*)}]
\item\label{P:diameter} For distinct $U,V\in\mathscr F$, $\diam_X\pi_U(V)\leq D$.
\item\label{P:equivariance} If $g$ is an isometry of $X$ preserving $\mathscr F$, then $\pi_{gU}(gV)=g\pi_U(V)$.
\item\label{P:finiteness} For each distinct pair $V,W$, only finitely many targets $U$ satisfy $d_U(V,W)>D$.
\item\label{P:strong} For pairwise distinct $U,V,W\in\mathscr F$,
  \begin{equation}
  \label{eq:strong-equality}
    d_U(V,W)>D \quad\Longrightarrow\quad \pi_W(V)=\pi_W(U).
  \end{equation}
\end{enumerate}
\end{lemma}

\begin{proof}
Fix a sufficiently small $\varepsilon>0$. Project $V$ to $U$ by taking, for every $x\in V$, all $u\in U$ with $d_X(x,u)\leq\dist(x,U)+\varepsilon$, and forming their union. These projections are nonempty and equivariant. Uniform quasiconvexity makes $\mathscr F$ a uniformly contracting family~\cite[Example~2.2(1)]{Yang14}, and Lemma~\ref{lem:all-scales} gives bounded intersection in Yang's sense.
Thus the projection sets have uniformly bounded diameter~\cite[Lemma~2.7]{Yang14}. Write $d_U^0$ for the projection distance defined by these sets. By~\cite[Appendix]{Yang14}, there is a uniform $\theta>0$ such that the Behrstock inequality
\[
  d_U^0(V,W)>\theta \quad\Longrightarrow\quad d_V^0(U,W)\leq\theta
\]
holds for pairwise distinct $U,V,W$, and for each distinct pair $V,W$ only finitely many $U$ satisfy $d_U^0(V,W)>\theta$.

Give each $U$ the metric induced by $X$. In the notation of~\cite[Section~4]{BBFS}, the uniform bound on projection diameters gives (P0), the Behrstock inequality gives (P1), and the finiteness of the set of $U$ with $d_U^0(V,W)>\theta$ for each fixed pair $V\ne W$ gives (P2). Symmetry (P3) and the triangle inequality (P4) follow from the definition of the projection distance. Write $\pi_U(V)$ for the projection sets obtained by the equivariant modification in Theorem~4.1 of the same paper. With $d_U$ computed from these sets, the first three properties hold for a common constant $D$. For the same $D$, Lemma~4.13 of the same paper gives the equality of projection sets in~\eqref{eq:strong-equality}.
\end{proof}

In Lemma~\ref{lem:exceptional-labels}, equality of two projection sets makes their coordinate swap preserve the average, so the terms of an alternating cochain cancel in pairs.

\Needspace{8\baselineskip}
\subsection{Orbit translates and finite projection sets}
\label{sec:geometric-data}

We record the geometric hypotheses and notation for the proof of Theorem~\ref{thm:intro-principle}.

\begin{assumption}
\label{def:geometric-datum}
Let $G$ act by isometries on a geodesic hyperbolic space $X$, and let $Y\subset X$ be nonempty. Write $\Hset=\Stab_G(Y)$ for its setwise stabilizer and $N=\Fix_G(Y)$ for its pointwise stabilizer. Let $\Heff=\Hset/N$ be the \emph{effective stabilizer}, with quotient map $\rho\colon\Hset\twoheadrightarrow\Heff$, and write $\heff=\rho(h)$ for $h\in\Hset$. Assume the following.
\begin{enumerate}[label=\textup{(\alph*)}]
\item\label{GD:effective} The group $\Heff$ acts properly and transitively on $Y$. Properness means that $\{\gamma\in\Heff:d_X(y,\gamma y)\leq R\}$ is finite for every $y\in Y$ and $R\geq0$.
\item\label{GD:separation} The family $G\cdot Y$ is uniformly quasiconvex and geometrically separated \textup{(}Definition~\textup{\ref{def:geom-sep})}.
\end{enumerate}
\end{assumption}

If the orbit map $\gamma\mapsto\gamma y_*$ at $y_*\in Y$ is bijective, we can use it to transport cochains from $\Heff$ to $Y$.
The next lemma shows that we can replace the space and the orbit to make the action of $\Heff$ free while still satisfying Assumption~\ref{def:geometric-datum} with the same effective stabilizer.

\begin{lemma}[Reduction to a free action]
\label{lem:free-reduction}
Suppose $(G\curvearrowright X,Y)$ satisfies Assumption~\textup{\ref{def:geometric-datum}}. Then there is a pair $(G\curvearrowright\widetilde X,\widetilde Y)$ such that the same assumption holds with the same groups $\Hset,N,\Heff$ and $\Heff$ acts freely on $\widetilde Y$.
\end{lemma}

\begin{proof}
Fix a point $y_*\in Y$. We construct $\widetilde X$ as follows. Since $N$ fixes $y_*$, the assignment $gN\mapsto gy_*$ defines a $G$-equivariant map from $G/N$ to $X$. For each coset $gN$, attach a separate edge of length $1$ at $gy_*$ with free endpoint $v_{gN}$. Let $\widetilde X$ be the resulting space with its path metric. Left translation on the edge labels extends the $G$-action isometrically to $\widetilde X$.

The labels identify $\widetilde Y=\{v_{hN}:h\in\Hset\}$ with $\Hset/N\subset G/N$. Thus its setwise and pointwise stabilizers are $\Hset$ and $N$, respectively, and $\Heff=\Hset/N$ acts freely and transitively on $\widetilde Y$.

The $G$-equivariant retraction $p\colon\widetilde X\to X$ collapsing the new edges is $1$-Lipschitz and moves each point by at most $1$. Thus $\widetilde X$ is quasi-isometric to $X$ and hence hyperbolic~\cite[Theorem~III.H.1.9]{BH99}, and properness of the $\Heff$-action on $\widetilde Y$ follows from properness on $Y$.
Since $\widetilde Y$ lies at Hausdorff distance $1$ from $Y$, its $G$-translates are uniformly quasiconvex. For each $R\geq0$, the identity $p(g\widetilde Y)=gY$ gives
\[
  \Delta_R^{\widetilde X}(\widetilde Y,g\widetilde Y)\leq\Delta_R^X(Y,gY)+2
  \qquad(g\notin\Hset).
\]
Lemma~\ref{lem:all-scales} bounds the right-hand side uniformly in $g$, giving geometric separation.
\end{proof}

We use the following convention through the end of Section~\ref{sec:extension-estimates}.

\begin{convention}[Free action and orbit metric]
\label{conv:geometric-datum}
Fix a pair $(G\curvearrowright X,Y)$ satisfying Assumption~\ref{def:geometric-datum} in which $\Heff$ acts freely on $Y$.

Set $\cB=G/\Hset$ and $B_*=\Hset$. The map $B=g\Hset\mapsto Y_B=gY$ is a $G$-equivariant bijection from $\cB$ to $G\cdot Y$. Give each $Y_B$ the induced metric $d_B$ and write $\diam_B$ for its diameter function. Fix $y_*\in Y$ and equip $\Heff$ with the left-invariant orbit metric
\[
  d_{\Heff}(\heff,\heff')=d_X(\heff y_*,\heff' y_*).
\]
For each representative $g$ of $B$, the map $\heff\mapsto g\heff y_*$ is an isometric bijection from $\Heff$ to $Y_B$. Properness gives finite balls in $\Heff$, so every bounded subset of $Y_B$ is finite. Apply Lemma~\ref{lem:forcing} to $G\cdot Y$ with projection constant $D$. For $B\ne C$, its diameter bound implies that $\pi_B(C):=\pi_{Y_B}(Y_C)$ is finite.
\end{convention}

\Needspace{5\baselineskip}
\subsubsection*{Projections indexed by cosets}
For cosets $C,C'\ne B$, write $d_B(C,C')$ for the projection distance $d_{Y_B}(Y_C,Y_{C'})$. For distinct $C,C'$, put
\begin{equation}
\label{eq:large-projection-set}
  \cB_{2D}(C,C')=\{B\in\cB\setminus\{C,C'\}:d_B(C,C')>2D\}.
\end{equation}
This set of projection targets is finite by Lemma~\ref{lem:forcing}\ref{P:finiteness}.

For $B\in\cB$ and $g\in G$, define the projection set of $g$ in $Y_B$ by
\[
  \pi_B(g) :=
  \begin{cases}
    \{gy_*\} & \text{if }g\Hset = B,\\
    \pi_B(g\Hset) & \text{if }g\Hset \neq B.
  \end{cases}
\]
For $g,g'\in G$, put $d_B(g,g')=\diam_B(\pi_B(g)\cup\pi_B(g'))$. By Lemma~\ref{lem:forcing}\ref{P:equivariance}, $\pi_{gB}(gg')=g\pi_B(g')$.

\Needspace{7\baselineskip}
\subsection{Exceptional cosets}
\label{sec:exceptional}

For $g_0,g_1,h\in G$, define the set of \emph{exceptional cosets} by
\begin{equation}
\label{def:exceptional}
  \begin{aligned}
  \cE(g_0,g_1;h)=\bigl\{B\in\cB:{}&
    d_B(g_0,g_1)>2D,\\[-2pt]
  & \pi_B(h)\ne\pi_B(g_0),\ \pi_B(h)\ne\pi_B(g_1)\bigr\}.
  \end{aligned}
\end{equation}
The following analogue of~\cite[Proposition~4.4]{FPS15} gives the bound per edge used in Lemma~\ref{lem:exceptional-labels}.

\begin{lemma}[At most five exceptional cosets]
\label{lem:five}
For every $g_0,g_1,h\in G$, we have $\#\cE(g_0,g_1;h)\leq5$.
\end{lemma}

\begin{proof}
Put $C_i=g_i\Hset$ for $i=0,1$ and $W=h\Hset$. If $C_0=C_1$, then $d_B(g_0,g_1)=\diam_B\pi_B(C_0)\leq D$ for $B\ne C_0$, so only $C_0$ can be exceptional. Suppose $C_0\ne C_1$. For $B\notin\{C_0,C_1,W\}$ we have $\pi_B(g_i)=\pi_B(C_i)$ and $\pi_B(h)=\pi_B(W)$. Thus every exceptional coset outside $\{C_0,C_1,W\}$ belongs to $\cB_{2D}(C_0,C_1)$.

For distinct $A,B\in\cB_{2D}(C_0,C_1)$, define the relation $<$ by
\[
  A<B \quad\Longleftrightarrow\quad d_A(C_0,B)>D.
\]
By~\cite[Proposition~2.3]{BBFS}, this is a total order on $\cB_{2D}(C_0,C_1)$. By~\cite[Lemma~2.2]{BBFS}, $A<B$ is also equivalent to $d_B(A,C_1)>D$. If $A<B$, applying \eqref{eq:strong-equality} to the two inequalities gives
\begin{equation}
\label{eq:ordered}
  A<B \quad\Longrightarrow\quad
  \pi_A(B)=\pi_A(C_1)\quad\text{and}\quad \pi_B(A)=\pi_B(C_0).
\end{equation}

Let $A<E$ be exceptional cosets outside $\{C_0,C_1,W\}$. Suppose there is a coset $B\in\cB_{2D}(C_0,C_1)$ with $A<B<E$. If $B=W$, then $\pi_A(W)=\pi_A(C_1)$ by \eqref{eq:ordered}, contradicting exceptionality at $A$. If $B\ne W$, then $\pi_A(W)\ne\pi_A(C_1)=\pi_A(B)$ and $\pi_E(W)\ne\pi_E(C_0)=\pi_E(B)$. By the contrapositive of \eqref{eq:strong-equality}, $d_B(A,W)\leq D$ and $d_B(W,E)\leq D$. But \eqref{eq:ordered} and the triangle inequality give
\[
  2D<d_B(C_0,C_1)=d_B(A,E)
     \leq d_B(A,W)+d_B(W,E)\leq 2D.
\]
Thus any two exceptional cosets outside $\{C_0,C_1,W\}$ are adjacent in the order, so at most two exceptional cosets lie outside this set. The set itself has at most three elements, giving $\#\cE(g_0,g_1;h)\leq 2+3=5$.
\end{proof}

\section{The extension operator}
\label{sec:extension}

We construct an operator extending cochains from the effective stabilizer $\Heff$ to $G$. Table~\ref{tab:notation} summarizes the notation for the construction and the estimates.

\begin{table}[htbp]
\centering
\small
\renewcommand{\arraystretch}{1.18}
\begin{tabular}{@{}p{0.24\textwidth}p{0.49\textwidth}>{\raggedright\arraybackslash}p{0.19\textwidth}@{}}
\hline
Notation & Meaning & Reference \\
\hline
$\pi_B(C),\pi_B(g)$
  & Projection sets in $Y_B$ for a coset $C\ne B$ and a vertex $g\in G$.
  & Section~\ref{sec:geometric-data} \\
$P_n^B(\bar g)$
  & Uniform average of the tuples of projected vertices in $Y_B$.
  & Definition~\ref{def:averaged-projections} \\
$K(\psi),\psi'$
  & Supremum of $|\psi|$ on simplices of diameter at most $2D$,
    and the cochain obtained by setting $\psi$ to zero on those simplices.
  & \eqref{def:truncation}, \eqref{eq:truncation} \\
$\varphi_B$
  & Transport of the cochain $\varphi$ from $\Heff$ to $Y_B$.
  & \eqref{eq:transport} \\
$\Theta^n\varphi$
  & Extension of $\varphi$ to $G$.
  & \eqref{eq:Theta} \\
$\cE(g_0,g_1;h),\cE(\bar g)$
  & Exceptional cosets for an edge and a third vertex, and their union over the edges of $\bar g$.
  & \eqref{def:exceptional}, Lemma~\ref{lem:exceptional-labels} \\
\hline
\end{tabular}
\par\vspace{4pt}
\caption{Notation for the construction and estimates of the extension operator.}
\label{tab:notation}
\end{table}

\subsection{Construction}
\label{sec:extension-operator}

We extend a cochain by evaluating its truncation on the averaged projection at each coset and summing over the cosets.

\begin{definition}[Averaged projection]
\label{def:averaged-projections}
For $n\geq0$ and $B\in\cB$, the \emph{averaged projection} is the linear map
$P_n^B\colon\R[G^{n+1}]\to\R[Y_B^{n+1}]$ given on an ordered tuple $\bar g=(g_0,\ldots,g_n)$ by
\[
  P_n^B(\bar g)
  = \frac{1}{\prod_{i=0}^n |\pi_B(g_i)|}
    \sum_{b_i\in\pi_B(g_i)} (b_0,\ldots,b_n).
\]
Here $\R[Z^{n+1}]$ is the real vector space on ordered $(n+1)$-tuples in $Z$.
\end{definition}

The coefficients are nonnegative and sum to $1$, so $\|P_n^B(\bar g)\|_1=1$. Deleting the $i$-th vertex sums the weights in that coordinate to $1$ and leaves the product of the other uniform averages. Thus $\partial_iP_{n+1}^B(\bar g)=P_n^B(\partial_i\bar g)$, and taking the alternating sum of the faces gives
\begin{equation}
\label{eq:projection-boundary}
  \partial P_{n+1}^B(\bar g)
  = P_n^B(\partial\bar g)\qquad(n\geq0).
\end{equation}

The averaged projection $P_n^B$ corresponds to the trace $\operatorname{tr}_n^B$ of Frigerio--Pozzetti--Sisto. The trace is given by this average at cosets where the union of the projection sets has diameter at least $2D$ and is zero elsewhere. In degrees $n\geq2$, it commutes with the boundary up to chains supported on simplices of diameter less than $2D$~\cite[Definitions~4.1,~4.5 and Proposition~4.9]{FPS15}.
To simplify the estimate for commutation with the coboundary, we take this average at every coset. This gives the exact chain identity \eqref{eq:projection-boundary}. We apply the cutoff when evaluating cochains.

Call a simplex in a metric space $(Z,d)$ \emph{small} if its diameter is at most $2D$. For an $n$-cochain $\psi$ on $Z$, put
\begin{equation}
\label{def:truncation}
  K(\psi):=\sup\{|\psi(\sigma)|:\sigma\in Z^{n+1}\text{ is small}\}
  \in[0,\infty].
\end{equation}
Define the \emph{truncation} of $\psi$ by
\begin{equation}
\label{eq:truncation}
  \psi'(\sigma) :=
  \begin{cases}
    \psi(\sigma) & \text{if }\sigma\text{ is not small}, \\
    0 & \text{if }\sigma\text{ is small}.
  \end{cases}
\end{equation}

For $\varphi\in\Calt^n(\Heff)^{\Heff}$, left translation moves the first vertex of any small simplex to $1_{\Heff}$ and the others into the finite closed ball of radius $2D$ about $1_{\Heff}$, so $K(\varphi)<\infty$. For $B=g\Hset$, use the isometric bijection of Convention~\ref{conv:geometric-datum} to transport $\varphi$ to $Y_B$ by
\begin{equation}
\label{eq:transport}
  \varphi_B(g\heff_0y_*,\ldots,g\heff_ny_*)
  =\varphi(\heff_0,\ldots,\heff_n).
\end{equation}
Replacing $g$ by $gh$ multiplies all coordinates on the left by $\rho(h)^{-1}$, so left invariance makes $\varphi_B$ independent of the representative. Transport preserves diameters and commutes with face maps, giving $K(\varphi_B)=K(\varphi)$, $(\varphi_B)'=(\varphi')_B$, and $\delta(\varphi_B)=(\delta\varphi)_B$.

Evaluating cochains linearly on chains, define
\begin{equation}
\label{eq:Theta}
  \Theta^n\varphi(\bar g)
  = \sum_{B\in\cB}
    (\varphi_B)'\bigl(P_n^B(\bar g)\bigr).
\end{equation}
Put $C_i=g_i\Hset$. A nonzero summand requires a tuple of projected vertices with $d_B(b_i,b_j)>2D$ for some $i<j$. If $B\notin\{C_0,\ldots,C_n\}$, then $b_i\in\pi_B(C_i)$ and $b_j\in\pi_B(C_j)$. Each such projection has diameter at most $D$, so $C_i\ne C_j$ and $B\in\cB_{2D}(C_i,C_j)$. Thus the sum is supported on
\[
  \{C_0,\ldots,C_n\}\ \cup\
  \bigcup_{\substack{i<j\\ C_i\ne C_j}}\cB_{2D}(C_i,C_j),
\]
which is finite by Lemma~\ref{lem:forcing}\ref{P:finiteness}.

For $a\in G$, equivariance of the projections and the identity $(\varphi_{aB})'(a\sigma)=(\varphi_B)'(\sigma)$ allow us to reindex \eqref{eq:Theta} by $B\mapsto aB$, giving $G$-invariance. Permuting vertices permutes the coordinates in the average, so alternation of $(\varphi_B)'$ gives alternation of $\Theta^n\varphi$. Hence $\Theta^n\colon\Calt^n(\Heff)^{\Heff}\to\Calt^n(G)^G$ is linear, and its value depends on each $g_i$ only through $g_iN$, as does $\pi_B(g_i)$.

\subsection{Cancellation and estimates}
\label{sec:extension-estimates}

We prove Theorem~\ref{thm:intro-principle}\textup{(i)} by bounding the error on restriction to $\Hset$ and the defect of the extension $\Theta^n\varphi$. We bound the number of nonzero summands in \eqref{eq:Theta} by choosing a third vertex for each edge as in~\cite[Lemma~4.6]{FPS15}.

\begin{lemma}[Exceptional cosets and cancellation in averaged projections]
\label{lem:exceptional-labels}
Let $m\geq2$ and $\bar g=(g_0,\ldots,g_m)\in G^{m+1}$. For each edge $\{i,j\}$ with $i<j$, choose a third index $k(i,j)\notin\{i,j\}$ and set
\[
  \cE(\bar g) := \bigcup_{i<j}\cE(g_i,g_j;g_{k(i,j)}).
\]
Then $\#\cE(\bar g)\leq5\binom{m+1}{2}$. If $B\notin\cE(\bar g)$ and $\psi$ is an alternating $m$-cochain on $Y_B$ that vanishes on small simplices, then $\psi(P_m^B(\bar g))=0$.
\end{lemma}

\begin{proof}
Put $P=P_m^B(\bar g)$ and suppose $\psi(P)\ne0$. The projection sets $\pi_B(g_i)$ are pairwise distinct, since swapping two coordinates with equal projection sets would fix $P$ and give $\psi(P)=-\psi(P)$ by alternation. As $\psi$ vanishes on small simplices, some tuple $(b_0,\ldots,b_m)$ in the support of $P$ has $d_B(g_i,g_j)\geq d_B(b_i,b_j)>2D$ for some $i<j$. For $k=k(i,j)$, \eqref{def:exceptional} now gives $B\in\cE(g_i,g_j;g_k)\subseteq\cE(\bar g)$. By Lemma~\ref{lem:five}, each of the $\binom{m+1}{2}$ edges contributes at most five cosets to this union.
\end{proof}

Parts \textup{(i)--(iii)} of the next theorem treat cochains on the effective stabilizer $\Heff$ and correspond to~\cite[Theorem~5.1]{FPS15}. Part \textup{(iv)} treats quasi-cocycles and corresponds to~\cite[Theorem~5.2]{FPS15}.

\begin{theorem}[Extension theorem]
\label{thm:extension}
Under Convention~\textup{\ref{conv:geometric-datum}}, for $n\geq1$ the operator in \eqref{eq:Theta},
\[
  \Theta^n\colon\Calt^n(\Heff)^{\Heff}\longrightarrow\Calt^n(G)^G,
\]
has the following properties for every $\varphi\in\Calt^n(\Heff)^{\Heff}$, where $K(\varphi)$ and $\varphi'$ are defined in \eqref{def:truncation} and \eqref{eq:truncation}, respectively.
\begin{enumerate}[label=\textup{(\roman*)}]
\item \emph{Restriction identity.} The restriction satisfies $\res_{\Hset}\Theta^n\varphi=\rho^*(\varphi')$. Consequently,
  \[
    \|\res_{\Hset}\Theta^n\varphi-\rho^*\varphi\|_\infty
    \leq K(\varphi).
  \]
\item \emph{Boundedness.} For bounded $\varphi$ and $n\geq2$,
  \[
    \|\Theta^n\varphi\|_\infty\leq5\binom{n+1}{2}\|\varphi\|_\infty.
  \]
\item \emph{Commutation with the coboundary up to bounded error.} We have
  \[
    \|\delta\Theta^n\varphi-\Theta^{n+1}(\delta\varphi)\|_\infty
    \leq10\binom{n+2}{2}K(\varphi).
  \]
\item \emph{Extension of quasi-cocycles.} If $\varphi\in\QZ_{\mathrm{alt}}^n(\Heff)^{\Heff}$, then $\Theta^n\varphi\in\QZ_{\mathrm{alt}}^n(G)^G$ and
  \[
    D(\Theta^n\varphi)
    \leq5\binom{n+2}{2}(D(\varphi)+2K(\varphi)).
  \]
\end{enumerate}
\end{theorem}

\begin{proof}
\textup{(i)} For $\bar h\in\Hset^{n+1}$, all the cosets $h_i\Hset$ equal $B_*$. By the support description following \eqref{eq:Theta}, only $B_*$ can contribute. Since $\pi_{B_*}(h_i)=\{\rho(h_i)y_*\}$, \eqref{eq:transport} gives $\Theta^n\varphi(\bar h)=(\rho^*(\varphi'))(\bar h)$. The error bound follows from $\|\varphi'-\varphi\|_\infty\leq K(\varphi)$.

\textup{(ii)} Lemma~\ref{lem:exceptional-labels} bounds the number of nonzero summands by $5\binom{n+1}{2}$, and $\|P_n^B(\bar g)\|_1=1$ bounds each summand in absolute value by $\|\varphi\|_\infty$.

\textup{(iii)} Put $\psi=\delta(\varphi')-(\delta\varphi)'$. Every face of a small simplex is small, so $\psi$ vanishes there and $\psi'=\psi$. On any other simplex, choose two vertices at distance greater than $2D$. Only small faces contribute to the error, and each must omit one of these two vertices. For any cochain $\eta$ with $K(\eta)<\infty$, these at most two terms give the estimate of~\cite[p.~1138, equation~(3)]{FPS15}
\begin{equation}
\label{eq:truncation-error}
  \|\delta(\eta')-(\delta\eta)'\|_\infty\leq 2K(\eta).
\end{equation}
Since transport commutes with truncation and the coboundary, \eqref{eq:projection-boundary} and \eqref{eq:Theta} give
\[
  \delta\Theta^n\varphi-\Theta^{n+1}(\delta\varphi)=\Theta^{n+1}\psi.
\]
Applying (ii) to $\psi$ in degree $n+1$ and using \eqref{eq:truncation-error} gives $\|\Theta^{n+1}\psi\|_\infty\leq10\binom{n+2}{2}K(\varphi)$.

\textup{(iv)} Applying (ii) to the bounded cochain $\delta\varphi$ in degree $n+1\geq2$ and using (iii) gives the stated defect bound by the triangle inequality.
\end{proof}

\subsection{Surjectivity of restriction}
\label{sec:abstract-coho}

We use the extension theorem from the previous subsection to prove Theorem~\ref{thm:intro-principle}\textup{(ii)}, including surjectivity of restriction to $\Hset$ when $N$ is finite.
We then obtain Corollary~\ref{cor:intro-free-restriction} on restriction to lifts of free subgroups.

\begin{proposition}[The image of restriction]
\label{prop:restriction-image}
Suppose $(G\curvearrowright X,Y)$ satisfies Assumption~\textup{\ref{def:geometric-datum}}. For all $n\geq2$,
\begin{equation}
\label{eq:pullback-extension}
  \rho^*\EHb^n(\Heff)\subseteq\res_\Hset\EHb^n(G).
\end{equation}
\end{proposition}

\begin{proof}
By Lemma~\ref{lem:free-reduction}, we may work under Convention~\ref{conv:geometric-datum}.
Given $\beta\in\EHb^n(\Heff)$, choose $\varphi\in\QZ_{\mathrm{alt}}^{n-1}(\Heff)^{\Heff}$ with $\beta=[\delta\varphi]_{\mathrm b}$ as in Section~\ref{sec:prelim-cohomology}.
As in~\cite[Proposition~6.1]{FPS15}, set $\alpha=[\delta\Theta^{n-1}\varphi]_{\mathrm b}$, which lies in $\EHb^n(G)$ by Theorem~\ref{thm:extension}(iv).
By part (i), $\res_\Hset\Theta^{n-1}\varphi-\rho^*\varphi$ is bounded, so $\res_\Hset\alpha=\rho^*\beta$.
\end{proof}

\begin{corollary}[Finite pointwise stabilizer]
\label{cor:finite-kernel}
Suppose $(G\curvearrowright X,Y)$ satisfies Assumption~\textup{\ref{def:geometric-datum}} and $N$ is finite. Then $\res_\Hset\colon\EHb^n(G)\to\EHb^n(\Hset)$ is surjective for every $n\geq2$.
\end{corollary}

\begin{proof}
For finite $N$, pullback along $\rho$ is an isomorphism in bounded cohomology by the mapping theorem~\cite[Chapter~7]{Monod01} and in ordinary real cohomology because $\mathrm H^q(N;\R)=0$ for $q>0$~\cite[Chapter~VII, \S6]{Brown82}. By naturality of the comparison map, $\rho^*\EHb^n(\Heff)=\EHb^n(\Hset)$, and \eqref{eq:pullback-extension} yields surjectivity.
\end{proof}

\begin{theorem}[Lifting free subgroups]
\label{thm:restriction}
Suppose $(G\curvearrowright X,Y)$ satisfies Assumption~\textup{\ref{def:geometric-datum}} and fix $n\geq2$. Let $L\leq\Heff$ be a free subgroup for which $\res_L\colon\EHb^n(\Heff)\to\EHb^n(L)$ is surjective. Lift a free basis of $L$ to $\Hset$ and let $F$ be the subgroup generated by the lifts. For any such choice of lifts, $\rho|_F\colon F\to L$ is an isomorphism. For every subgroup $G'\leq G$ containing $F$, restriction induces surjections
\[
\begin{gathered}
  \EHb^n(G')\twoheadrightarrow\EHb^n(F),\qquad
  \Hb^n(G')\twoheadrightarrow\Hb^n(F),\\
  \rEHb^n(G')\twoheadrightarrow\rEHb^n(F),\qquad
  \rHb^n(G')\twoheadrightarrow\rHb^n(F).
\end{gathered}
\]
\end{theorem}

\begin{proof}
The chosen lifts define a homomorphism $s\colon L\to\Hset$ with image $F$. Since $\rho\circ s$ is the inclusion $L\hookrightarrow\Heff$, the restriction $\rho|_F\colon F\to L$ is an isomorphism. Restricting \eqref{eq:pullback-extension} to $F$ and using the assumed surjectivity of $\res_L$ gives
\[
  \res_F^G\EHb^n(G)
  \ \supseteq\ (\rho|_F)^*\res_L^{\Heff}\EHb^n(\Heff)
  \ =\ \EHb^n(F).
\]
By \eqref{eq:restriction-composition}, this gives the first surjection for every $F\leq G'\leq G$. Since $F$ is free and $n\geq2$, we have $\mathrm H^n(F)=0$ and hence $\EHb^n(F)=\Hb^n(F)$, which gives the second surjection. Both descend to the reduced spaces by Section~\ref{sec:prelim-cohomology}.
\end{proof}

The space $\Hb^2(F_2)$ is an infinite-dimensional Banach space~\cite[Corollaries~2.15 and~6.7]{Fri17}. Since $\mathrm H^2(F_2)=0$, we have $\rEHb^2(F_2)=\Hb^2(F_2)$, with dimension at least $2^{\aleph_0}$.

Since $\mathrm H^3(F_2)=0$, it follows from~\cite[Corollary~1.6]{Farre22} that $\dim_\R\rEHb^3(F_2)\geq2^{\aleph_0}$.
For any countable group $J$ and $n=2,3$, there are at most $2^{\aleph_0}$ bounded functions $J^{n+1}\to\R$, so $\dim_\R\rEHb^n(J)\leq2^{\aleph_0}$. Taking $J=F_2$ gives
\begin{equation}
\label{eq:free-rank-two-dimension}
  \dim_\R\rEHb^n(F_2)=2^{\aleph_0}\qquad (n=2,3).
\end{equation}

\begin{lemma}[Hyperbolicity of the effective stabilizer]
\label{lem:effective-hyperbolic}
Under Assumption~\textup{\ref{def:geometric-datum}}, the effective stabilizer $\Heff$ is a finitely generated hyperbolic group. For a word metric on $\Heff$, the orbit map $\Heff\to X$ is a quasi-isometric embedding.
\end{lemma}
\begin{proof}
Fix $y_*\in Y$, choose a quasiconvexity constant $\kappa$ for $Y$, and set $R=2\kappa+3$. By properness, $S=\{s\in\Heff:d_X(y_*,sy_*)\leq R\}$ is finite.
For $\gamma\in\Heff$, subdivide a geodesic $[y_*,\gamma y_*]$ of length $\ell$ into $m\leq\ell+1$ segments of length at most $1$. By quasiconvexity, choose an orbit point $\gamma_i y_*$ within $\kappa+1$ of each interior subdivision point.
With $\gamma_0=1$ and $\gamma_m=\gamma$, consecutive orbit points are at distance at most $2(\kappa+1)+1=R$, so each $\gamma_{i-1}^{-1}\gamma_i$ lies in $S$.
Thus $S$ generates $\Heff$ and $\ell/R\leq|\gamma|_S\leq m\leq\ell+1$. The orbit map is therefore a quasi-isometric embedding, and hyperbolicity of $X$ implies that $\Heff$ is hyperbolic~\cite[Chapter~III.H, Theorem~1.9]{BH99}.
\end{proof}

\begin{lemma}[A consequence of {\cite{FPS15}}]
\label{lem:ah}
Every acylindrically hyperbolic group $G$ contains a subgroup $L\cong F_2$ for which the restriction map $\res_L\colon\EHb^n(G)\twoheadrightarrow\EHb^n(L)$ is surjective in every degree $n\geq2$.
\end{lemma}

\begin{proof}
By~\cite[Theorem~6.4 and Corollary~1.2]{FPS15}, $G$ has a hyperbolically embedded subgroup $J=L\times K$, with $L\cong F_2$ and $K$ finite, for which restriction $\EHb^n(G)\to\EHb^n(J)$ is surjective for every $n\geq2$. Pullback along the projection $J\to L$ is a right inverse to restriction from $J$ to $L$. The composite of the two restriction maps is therefore surjective from $G$ to $L$.
\end{proof}

\begin{corollary}[Non-elementary effective stabilizers]
\label{cor:non-elementary-effective}
Suppose Assumption~\textup{\ref{def:geometric-datum}} holds and the effective stabilizer $\Heff$ is non-elementary. Then there is a free subgroup $F<\Hset$ of rank two for which the restriction maps in Theorem~\textup{\ref{thm:restriction}} are surjective in every degree $n\geq2$. For every subgroup $G'\leq G$ containing $F$, $\dim_\R\rEHb^3(G')\geq2^{\aleph_0}$.
\end{corollary}

\begin{proof}
The non-elementary group $\Heff$ is hyperbolic by Lemma~\ref{lem:effective-hyperbolic}, hence acylindrically hyperbolic~\cite{Osi16}. Lemma~\ref{lem:ah} supplies a single $L\cong F_2$ for all $n\geq2$. Fixing lifts of a free basis of $L$, we obtain the required surjections for the resulting $F$ in every such degree by Theorem~\ref{thm:restriction}. The degree-three surjection and \eqref{eq:free-rank-two-dimension} give the dimension bound.
\end{proof}

\begin{remark}[Comparison with the hyperbolic embedding criterion]
\label{rem:dgo-comparison}
Under Assumption~\ref{def:geometric-datum}, $\Hset$ acts properly on $Y$ if and only if $N$ is finite, since $\Heff=\Hset/N$ acts properly and $N$ is contained in the stabilizer $\Hset_{y_*}$ of $y_*$ in $\Hset$.
If $N$ is finite, the orbit $Y$ is quasiconvex and \eqref{eq:one-sided-separation} gives geometric separation, so~\cite[Theorem~4.42]{DGO17} implies that $\Hset$ is hyperbolically embedded in $G$.
Thus the surjectivity of restriction in Corollary~\ref{cor:finite-kernel} also follows from~\cite[Proposition~6.1]{FPS15}.
In particular, if $N$ is finite, $Y$ is unbounded, and $G\cdot Y\ne\{Y\}$, then $\Hset$ is an infinite proper subgroup of $G$, so $G$ is acylindrically hyperbolic~\cite[Theorem~1.2]{Osi16}.
\end{remark}

\begin{proof}[Proof of Theorem~\textup{\ref{thm:intro-principle}}]
Lemma~\ref{lem:effective-hyperbolic} gives finite generation and hyperbolicity of $\Heff$. By Lemma~\ref{lem:free-reduction}, we may work under Convention~\ref{conv:geometric-datum} and apply Theorem~\ref{thm:extension} to obtain \textup{(i)}. Proposition~\ref{prop:restriction-image} and Corollary~\ref{cor:finite-kernel} give \textup{(ii)}.
\end{proof}

\begin{proof}[Proof of Corollary~\textup{\ref{cor:intro-free-restriction}}]
Fix lifts of a free basis of $L$ and apply Theorem~\ref{thm:restriction} to these lifts in every degree $n\geq2$.
If $\Gamma$ is free, restriction to $L=\Gamma$ is the identity. If $\Gamma$ is non-elementary, the proof of Corollary~\ref{cor:non-elementary-effective} gives a single $L\cong F_2$ for all these degrees.
\end{proof}

\section{Big mapping class groups}
\label{sec:mcg}

To prove Theorem~\ref{thm:intro-mcg}, we use the hyperbolic space of Horbez, Qing, and Rafi. In the curve graph of a finite-type subsurface $K$, we choose an orbit $Y$ of a rank-two free group. We determine the effective stabilizer of $Y$ in the ambient space and prove geometric separation of $G\cdot Y$.

\subsection{A hyperbolic space for a big mapping class group}
\label{sec:mcg-pieces}

Let $S$ be an infinite-type surface, put $G=\Map(S)$, and fix a connected nondisplaceable finite-type subsurface $K\subset S$. Assume that $K$ has finitely many boundary curves, none bounding a disk or a once-punctured disk in $S$~\cite[Section~2.1]{HQR22}. Cap each boundary component of $K$ with a once-punctured disk to obtain $\widehat K$. Since $K$ has boundary, $\widehat K$ has at least one puncture. A surface of genus $g$ with $p$ punctures has complexity $\xi=3g+p-3$. We require $\xi(\widehat K)\geq2$ and exclude the twice-punctured torus.

Let $\Stab_G([K])$ be the stabilizer of the isotopy class of $K$. The map
\[
  \rho_K\colon\Stab_G([K])\longrightarrow\Map(\widehat K)
\]
is given by restriction to $K$ followed by capping~\cite[Lemmas~3.3--3.4]{HQR22}. The kernel $\ker\rho_K$ contains every mapping class supported outside $K$.

For each isotopy class $[gK]$ of a translate of $K$, let $X_{gK}$ be the subgraph of $\mathcal C(S)$ spanned by the essential nonperipheral curves in $gK$, with its intrinsic graph metric. By~\cite[Lemmas~3.1--3.2]{HQR22}, $X_K$ is naturally isomorphic to the curve graph of $K$. Capping preserves the isotopy classes of essential nonperipheral curves and their disjointness, so we identify $X_K$ with $\mathcal C(\widehat K)$. Let $X$ be the space obtained by Horbez, Qing, and Rafi~\cite[Section~3]{HQR22} from the family $\{X_{gK}:g\in G\}$ using the construction of Bestvina, Bromberg, and Fujiwara~\cite{BBF15}.

\begin{proposition}[A consequence of {\cite[\S 3]{HQR22}}]
\label{prop:hqr-pieces}
The space $X$ is hyperbolic and has the following properties.
\begin{enumerate}[label=\textup{(\roman*)}]
\item The group $G$ acts by isometries on $X$, with $gX_{hK}=X_{ghK}$.
\item Each $X_{gK}$ embeds isometrically in $X$ as a geodesically convex subspace.
\item For every $R\geq0$ there exists $M_R<\infty$ such that $\Delta_R^X(X_{gK},X_{hK})\leq M_R$ whenever $X_{gK}\ne X_{hK}$.
\item We have $\Stab_G(X_K)=\Stab_G([K])$, and $gx=\rho_K(g)x$ for every $g\in\Stab_G([K])$ and $x\in X_K$. In particular, $\ker\rho_K$ fixes $X_K$ pointwise.
\end{enumerate}
\end{proposition}

\begin{proof}
The hyperbolicity of $X$ and parts (i) and (ii) follow from~\cite[Proposition~3.8 and Theorem~3.7]{HQR22} applied to the uniformly hyperbolic curve graphs~\cite{MM99}.
For distinct curve graphs $U,V$, the image $P$ of the nearest-point projection of $V$ to $U$ has uniformly bounded diameter by~\cite[Corollary~4.10]{BBF15} and axiom (P0).
For $x\in N_R(U)\cap N_R(V)$, the triangle inequality gives $\dist(x,P)\leq 2\dist(x,V)+\dist(x,U)\leq3R$, so $\Delta_R^X(U,V)\leq\diam_X(P)+6R$, proving (iii).
In (iv), the stabilizer equality follows from~\cite[Lemma~3.5(1)]{HQR22} and the action formula from the definition of $\rho_K$.
\end{proof}

Let $\PMap(\widehat K)$ denote the pure mapping class group of $\widehat K$, consisting of the mapping classes that fix each puncture. Applying~\cite[Proposition~3.19]{FarbMargalit12} to the boundary components in turn, we can lift each such class to a homeomorphism of $K$ fixing $\partial K$ pointwise. Extending this homeomorphism by the identity outside $K$ gives a lift under $\rho_K$ supported on $K$, proving $\PMap(\widehat K)\leq\rho_K(\Stab_G([K]))$.

\subsection{Orbits of free subgroups in the curve graph}
\label{sec:mcg-finite}

For a finite-type surface $\Sigma$, put $G=\Map(\Sigma)$ and $Z=\mathcal C(\Sigma)$. We choose pure generators so that they lift to mapping classes supported on $K$ when $\Sigma=\widehat K$ (Section~\ref{sec:mcg-pieces}), and compute orbit stabilizers in $G$ because a class preserving $[K]$ may permute the punctures of $\widehat K$. For a loxodromic WPD element $g$, let $E_G(g)$ denote the unique maximal virtually cyclic subgroup of $G$ containing $g$~\cite[Definition~6.1 and Lemma~6.5]{DGO17}.

\begin{lemma}[A Schottky subgroup of the pure mapping class group]
\label{lem:pure-pA}
Let $\Sigma$ be a connected orientable surface of finite type, without boundary and with at least one puncture. Assume that $\xi(\Sigma)\geq2$ and that $\Sigma$ is not a twice-punctured torus. There is a rank-two Schottky subgroup $P=\langle a,b\rangle\leq\PMap(\Sigma)$ whose orbit map $P\to Z$ is a quasi-isometric embedding. The generator $a$ is pseudo-Anosov, satisfies WPD for the $G$-action on $Z$, and has $E_G(a)\cong\Z$.
\end{lemma}

\begin{proof}
By~\cite[proof of Lemma~3.7, p.~2252]{HS23}, there is a pseudo-Anosov $p\in G$ with $E_G(p)=\langle p\rangle$. Since $G\curvearrowright Z$ is non-elementary, choose a pseudo-Anosov $q$ independent of $p$. Take sufficiently high positive powers $a=p^m$ and $b=q^n$ fixing every puncture. By the Schottky construction in~\cite[proof of Proposition~2, pp.~73--74]{BF02}, they freely generate a subgroup $P\leq\PMap(\Sigma)$ whose orbit map into $Z$ is a quasi-isometric embedding. The pseudo-Anosov $a$ satisfies WPD for $G\curvearrowright Z$~\cite[Proposition~11]{BF02}, and $E_G(a)=E_G(p)=\langle p\rangle\cong\Z$~\cite[Lemma~6.5 and Corollary~6.6]{DGO17}.
\end{proof}

\begin{proposition}[A geometrically separated orbit of a pure subgroup]
\label{prop:pure-orbit}
Let $\Sigma$ be as in Lemma~\textup{\ref{lem:pure-pA}}. There are a subgroup $\widehat F\leq\PMap(\Sigma)$ with $\widehat F\cong F_2$ and a point $y_*\in\mathcal C(\Sigma)$ for which the orbit $Y=\widehat Fy_*$ has the following properties.
\begin{enumerate}[label=\textup{(\roman*)}]
\item $\Stab_{\Map(\Sigma)}(Y)=\widehat F$ and $\Fix_{\Map(\Sigma)}(Y)=\{1\}$.
\item The orbit map $\widehat F\to\mathcal C(\Sigma)$ is an injective quasi-isometric embedding.
\item The family $\Map(\Sigma)\cdot Y$ is uniformly quasiconvex and geometrically separated in $\mathcal C(\Sigma)$.
\end{enumerate}
\end{proposition}

\begin{proof}
Applying~\cite[\S4.1 and Proposition~4.3]{HQR22} to $P$ and $a$ from Lemma~\ref{lem:pure-pA} with $A=\varepsilon=1$ gives a rank-two free subgroup $\widehat F\leq P$ and an almost convex subset $Q\subset Z$ with $\Stab_G(Q)=\widehat F$. The injectivity radius $M=\operatorname{inj}_Z(\widehat F,Q)\geq\delta>0$ bounds $\Delta_{20\delta}^Z(Q,tQ)$ for every $t\notin\widehat F$.

Fix $y_*\in Q$ and set $Y=\widehat F y_*\subset Q$. The orbit map is injective since $M>0$. It is the composite of the quasi-isometric embeddings $\widehat F\hookrightarrow P$ (as for any finitely generated subgroup of a free group~\cite[Section~7]{KM02}) and $P\to Z$. This proves (ii), and $Y$ is unbounded and quasiconvex~\cite[Lemma~3.1\textup{(a)}]{DGO17}.

Any two points of $Q$ are joined by three geodesic segments in $Q$, so slimness of geodesic quadrilaterals makes $Q$ $2\delta$-quasiconvex. Lemma~\ref{lem:all-scales} applied to $G\cdot Q$ at $R_0=20\delta$ now gives
\[
  \Delta_R^Z(Y,tY)\leq\Delta_R^Z(Q,tQ)\leq M+2R+4\delta
  \qquad(R\geq0,\ t\in G\setminus\widehat F).
\]
Since $Y$ is unbounded, the case $R=0$ gives $\Stab_G(Y)=\widehat F$. Injectivity of the orbit map then gives $\Fix_G(Y)=\{1\}$, proving (i). The translates of $Y$ are uniformly quasiconvex by isometry and geometrically separated by the displayed bound, proving (iii).
\end{proof}

\subsection{Effective stabilizers and surjectivity of restriction}
\label{sec:mcg-generic}

Return to $G=\Map(S)$ and take $Y=\widehat F y_*\subset X_K=\mathcal C(\widehat K)$ from Proposition~\ref{prop:pure-orbit}. For every $g\in G$, we have $gY\subset gX_K=X_{gK}$.

\begin{proposition}[The effective stabilizer and geometric separation]
\label{prop:mcg-effective-separation}
For $Y=\widehat F y_*$, we have
\[
  \Stab_G(Y)=\rho_K^{-1}(\widehat F),\qquad
  \Fix_G(Y)=\ker\rho_K,
\]
where the preimage is taken in $\Stab_G([K])$. In particular, $(G\curvearrowright X,Y)$ satisfies Assumption~\textup{\ref{def:geometric-datum}}, and $\rho_K$ induces an isomorphism
\[
  \Heff=\Stab_G(Y)/\Fix_G(Y)\xrightarrow{\ \cong\ }\widehat F\cong F_2.
\]
\end{proposition}

\begin{proof}
If $X_{gK}\ne X_K$, then $Y\subset X_K$ and $gY\subset X_{gK}$, so Proposition~\ref{prop:hqr-pieces}(iii) bounds $\diam_X(Y\cap N_R(gY))$ uniformly in $g$ for each $R\geq0$. Since $Y$ is unbounded by Proposition~\ref{prop:pure-orbit}(ii), the case $R=0$ shows that every element preserving $Y$ preserves $X_K$. The action formula in Proposition~\ref{prop:hqr-pieces}(iv) and Proposition~\ref{prop:pure-orbit}(i) therefore give $\Stab_G(Y)=\rho_K^{-1}(\widehat F)$ and $\Fix_G(Y)=\ker\rho_K$. Every element of $\widehat F$ is pure and hence lifts by Section~\ref{sec:mcg-pieces}, so $\Heff\cong\widehat F$. Its action on $Y=\widehat F y_*$ is transitive and is proper by Proposition~\ref{prop:pure-orbit}(ii).

If $X_{gK}=X_K$ and $gY\ne Y$, then $gY=\rho_K(g)Y$. Since $X_K$ embeds isometrically in $X$, we can compute the same one-sided overlap in $X_K$, where Proposition~\ref{prop:pure-orbit}(iii) and Lemma~\ref{lem:all-scales} bound its diameter uniformly for each $R$. The two cases and \eqref{eq:one-sided-separation} give geometric separation of $G\cdot Y$. Uniform quasiconvexity follows from Proposition~\ref{prop:pure-orbit}(iii), geodesic convexity of $X_K$, and the isometric $G$-action.
\end{proof}

\begin{theorem}[Lifting the pure free subgroup]
\label{thm:mcg-lifts}
Let $u_1,u_2$ be a free basis of $\widehat F$. Their lifts under $\rho_K$ can be chosen to have support in $K$.

For any lifts $f_1,f_2\in\Stab_G([K])$ with $\rho_K(f_i)=u_i$, regardless of their support, the subgroup $F=\langle f_1,f_2\rangle$ is isomorphic to $F_2$. For every $F\leq G'\leq G$ and every $n\geq2$, restriction induces surjections
\[
\begin{gathered}
  \EHb^n(G')\twoheadrightarrow\EHb^n(F),\qquad
  \Hb^n(G')\twoheadrightarrow\Hb^n(F),\\
  \rEHb^n(G')\twoheadrightarrow\rEHb^n(F),\qquad
  \rHb^n(G')\twoheadrightarrow\rHb^n(F).
\end{gathered}
\]
\end{theorem}

\begin{proof}
Since the $u_i$ are pure, Section~\ref{sec:mcg-pieces} gives lifts supported on $K$. By Proposition~\ref{prop:mcg-effective-separation}, arbitrary lifts $f_i$ lie in $\Stab_G(Y)$ and project to a free basis of $\Heff$, so Theorem~\ref{thm:restriction} applies with $L=\Heff$, for which restriction is the identity in every degree.
\end{proof}

\begin{proof}[Proof of Theorem~\textup{\ref{thm:intro-mcg}}]
First fill in all complementary disks and once-punctured disks of the given subsurface. Then enlarge it into an infinite-type complementary component, choosing the new boundary curves as in Section~\ref{sec:mcg-pieces}. By adding genus or separating enough ends, we obtain a connected finite-type subsurface $K$ with $\xi(\widehat K)\geq3$. Since $K$ contains the original subsurface, it is nondisplaceable (compare the remark following~\cite[Definition~4.4]{HQR22}). Choose both lifts supported on $K$ in Theorem~\ref{thm:mcg-lifts} to obtain the four surjections for every $F\leq G'\leq G$. The degree-three surjection for $G'=G$ and \eqref{eq:free-rank-two-dimension} give $\dim_\R\rEHb^3(G)\geq2^{\aleph_0}$.
\end{proof}

\section{The plane minus a Cantor set and braided Thompson groups}
\label{sec:cantor-braided}

\subsection{The plane minus a Cantor set}\label{sec:cantor}

\begin{figure}[htbp]
\centering
\begin{tikzpicture}[scale=.92, transform shape,font=\small,line cap=round,line join=round]
  \draw (0,0)--(.45,.53)--(.9,0) (2.05,0)--(2.50,.53)--(2.95,0)
        (.45,.53)--(1.475,1.12)--(2.50,.53);
  \node[above] at (1.475,1.12) {$T$};
  \foreach \x/\i in {0/1,.9/2,2.05/3,2.95/4}{
    \fill (\x,0) circle (1.35pt);
    \node[below] at (\x,0) {$\i$};
  }
  \begin{scope}[shift={(4.65,.42)}]
    \fill[black!14] (-.92,-1.03) rectangle (6.52,1.22);
    \node at (-.34,.85) {$K_T$};
    \node[anchor=east] at (5.80,.88) {toward the isolated end $\infty$};
    \draw[-{Stealth[length=1.8mm]}] (5.83,.88)--(6.68,1.12);
    \foreach \x/\i in {0/1,1.4/2,4.2/3,5.6/4}{
      \begin{scope}[xshift=\x cm]
        \draw[fill=white] (0,0) circle (.56);
        \node at (0,.25) {$C_{\i}$};
        \foreach \a in {-.36,-.20,.12,.28}{
          \draw[blue!55!black,line width=.95pt,line cap=butt] (\a,-.03)--++(.08,0);
        }
        \node at (0,-.29) {$D_{\i}$};
      \end{scope}
    }
  \end{scope}
\end{tikzpicture}
\caption{The shaded region and its boundary circles represent $K_T$ for the four-leaf tree shown. The segments in each $D_i$ depict the second stage of the ternary construction of $C_i$.}
\label{fig:cantor-subsurface}
\end{figure}
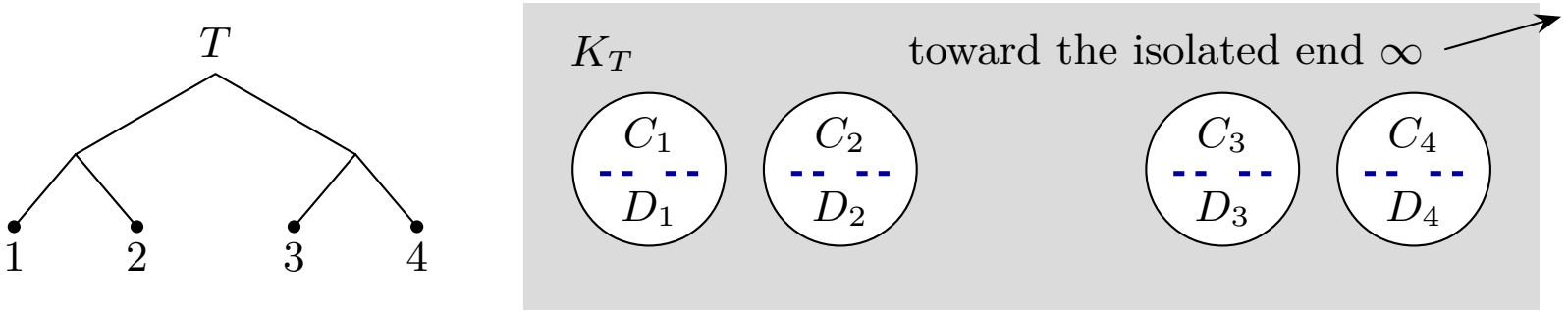

Write $S=\R^2\setminus C$. By Richards's classification theorem~\cite[Theorem~1]{Richards63}, we may take $C$ to be the standard ternary Cantor set on the real axis. Fix a finite rooted binary tree $T$ with $r\geq4$ leaves. For the clopen partition $C=C_1\sqcup\cdots\sqcup C_r$ determined by its leaves, choose pairwise disjoint closed disks $D_i$ with $C_i\subset\operatorname{int}(D_i)$ and set $K_T=S\setminus\bigcup_{i=1}^r\operatorname{int}(D_i)$ (Figure~\ref{fig:cantor-subsurface}).

The subsurface $K_T$ is a connected planar surface of finite type with $r$ boundary components and one puncture at $\infty$. Every homeomorphism $f$ of $S$ fixes its unique isolated end $\infty$, so $K_T\cap f(K_T)$ contains a neighborhood of $\infty$. Thus $K_T$ is nondisplaceable, and Theorem~\ref{thm:intro-mcg} gives Theorem~\ref{thm:intro-plane}.

Capping the boundary components gives a sphere $\widehat K_T$ with $r+1$ punctures, so $\xi(\widehat K_T)=r-2\geq2$. The boundary conditions of Section~\ref{sec:mcg-pieces} hold because infinitely many ends of $S$ lie on each side of every $\partial D_i$. Choose $\widehat F\leq\PMap(\widehat K_T)$ and its orbit $Y=\widehat F y_*\subset X_{K_T}$ as in Proposition~\ref{prop:pure-orbit}. The Dehn twist $T_{\partial D_1}$ has infinite order since $\partial D_1$ is essential in $S$, and lies in $\ker\rho_{K_T}$ since it can be supported in an annulus inside $D_1$ disjoint from $K_T$. Proposition~\ref{prop:mcg-effective-separation} therefore gives
\[
  \Z\cong\langle T_{\partial D_1}\rangle\leq\ker\rho_{K_T}=\Fix_{\Map(S)}(Y).
\]
This infinite subgroup fixes $y_*$, so the action of $\Stab_{\Map(S)}(Y)$ on $X$ fails the properness hypothesis of the hyperbolic embedding criterion in~\cite[Theorem~4.42]{DGO17} (see Remark~\ref{rem:dgo-comparison}).

\subsection{Braided Thompson groups}\label{sec:braided}

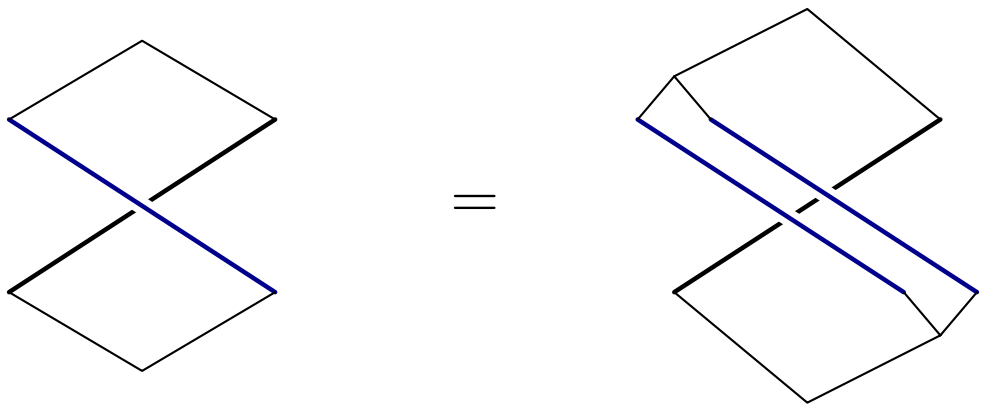
\begin{figure}[htbp]
\centering
\begin{tikzpicture}[x=1.1cm,y=.84cm,line cap=round,line join=round,
  strand/.style={line width=.85pt},front/.style={strand,blue!55!black,
    preaction={draw=white,line width=3.3pt}}]
  \draw[strand] (.8,.68)--(-.8,-.68);
  \draw[front] (-.8,.68)--(.8,-.68);
  \draw (-.8,.68)--(0,1.3)--(.8,.68)
        (-.8,-.68)--(0,-1.3)--(.8,-.68);
  \node at (2,0) {\Large $=$};
  \begin{scope}[xshift=4.4cm]
    \draw[strand] (.8,.68)--(-.8,-.68);
    \draw[front] (-1.02,.68)--(.58,-.68);
    \draw[front] (-.58,.68)--(1.02,-.68);
    \draw (-.8,1.02)--(0,1.55)--(.8,.68)
          (-1.02,.68)--(-.8,1.02)--(-.58,.68)
          (-.8,-.68)--(0,-1.55)--(.8,-1.02)
          (.58,-.68)--(.8,-1.02)--(1.02,-.68);
  \end{scope}
\end{tikzpicture}
\caption{Both strands created by the expansion pass in front of the third strand.}
\label{fig:braid-expansion}
\end{figure}

Following~\cite[Section~2]{FFLZ24}, we represent an element of $\mathrm{bV}$ by a diagram $[T_-,\beta,T_+]$, with the braid $\beta$ read from the leaves of the lower rooted binary tree $T_+$ to those of the upper tree $T_-$. An \emph{expansion} splits a strand into two parallel strands and adds a caret at the corresponding leaf of each tree (Figure~\ref{fig:braid-expansion}). Two diagrams represent the same element exactly when they are related by a sequence of expansions and their inverses.

The pure braided Thompson group $\mathrm{bF}$ consists of the classes that admit a representative $[T_-,\beta,T_+]$ with $\beta$ pure. The natural projection from $\mathrm{bV}$ onto Thompson's group $V$ replaces the braid by the permutation it induces. Its kernel $\mathrm{bP}$ consists of the classes represented by $[T,\beta,T]$ with $\beta$ pure. In $\mathrm{rV}$, ribbons replace the strands and expansions respect their twists.

For the $r$-leaf tree $T$ of Section~\ref{sec:cantor}, the pure braid group on $r$ strands embeds by
\[
  \iota_T\colon\mathrm{PB}_r\hookrightarrow\mathrm{bP},\qquad
  \beta\longmapsto[T,\beta,T].
\]
Refining a leaf embeds $\mathrm{PB}_r$ in $\mathrm{PB}_{r+1}$ by strand expansion, and $\mathrm{bP}$ is the direct limit over these finite trees~\cite[Section~1, Proposition~1.1]{BGM08}.

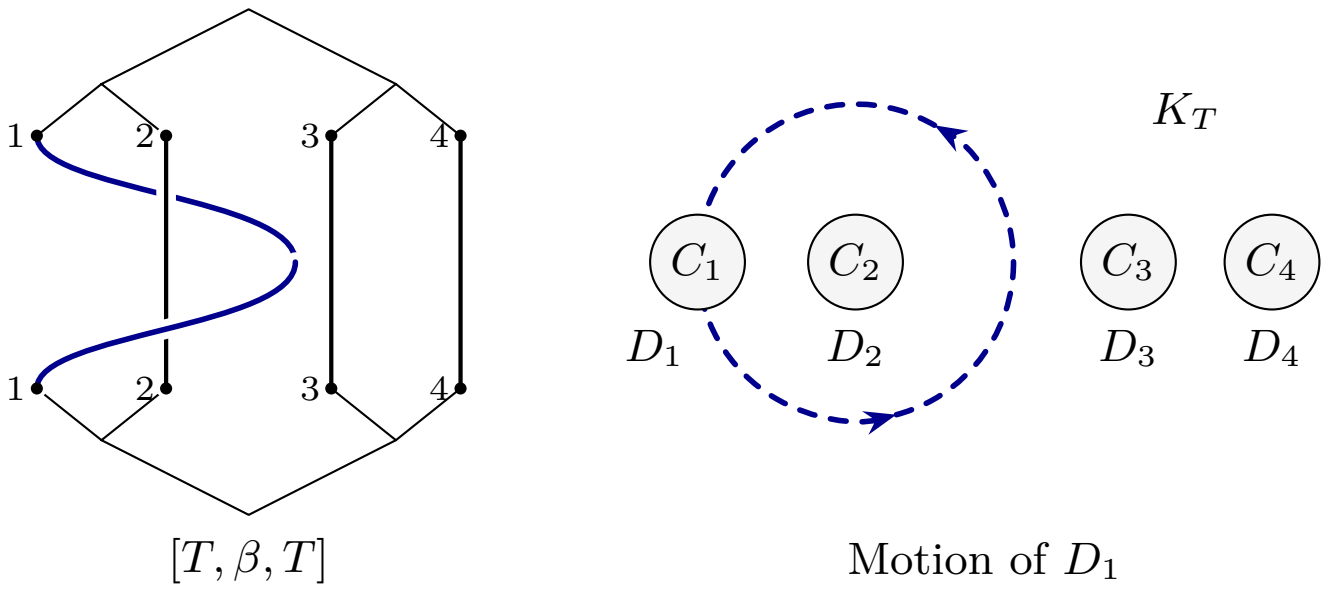
\begin{figure}[htbp]
\centering
\begin{tikzpicture}[scale=.95, transform shape,line cap=round,line join=round,font=\small,
  moving/.style={blue!55!black,line width=1.05pt},
  over/.style={preaction={draw=white,line width=3.7pt}}]
  \foreach \sign in {1,-1}{
    \begin{scope}[yscale=\sign]
      \draw (0,.88)--(.45,1.24)--(.9,.88)
            (2.05,.88)--(2.50,1.24)--(2.95,.88)
            (.45,1.24)--(1.475,1.76)--(2.50,1.24);
    \end{scope}
  }
  \draw[moving] (0,.88) .. controls (0,.49) and (1.8,.46) .. (1.8,0);
  \draw[over,line width=.8pt] (.9,.88)--(.9,-.88);
  \draw[moving,over] (1.8,0) .. controls (1.8,-.46) and (0,-.49) .. (0,-.88);
  \foreach \x in {2.05,2.95}{\draw[line width=.8pt] (\x,.88)--(\x,-.88);}
  \foreach \y in {.88,-.88}{
    \foreach \x/\i in {0/1,.9/2,2.05/3,2.95/4}{
      \fill (\x,\y) circle (1.2pt);
      \node[left,inner sep=2pt,font=\scriptsize] at (\x,\y) {$\i$};
    }
  }
  \node at (1.475,-2.08) {$[T,\beta,T]$};
  \begin{scope}[xshift=4.6cm]
    \begin{scope}[xshift=1.1cm,radius=1.1cm]
      \draw[moving,dashed,-{Stealth[length=2.1mm]}] (-180:1.1cm) arc (-180:-75:1.1cm);
      \draw[moving,dashed,-{Stealth[length=2.1mm]}] (-75:1.1cm) arc (-75:60:1.1cm);
      \draw[moving,dashed] (60:1.1cm) arc (60:180:1.1cm);
    \end{scope}
    \foreach \x/\i/\dx in {0/1/-3mm,1.1/2/0mm,3/3/0mm,4/4/0mm}{
      \draw[fill=black!4] (\x,0) circle (.33);
      \node at (\x,0) {$C_{\i}$};
      \node[below,xshift=\dx] at (\x,-.35) {$D_{\i}$};
    }
    \node at (3.4,1.05) {$K_T$};
    \node at (2,-2.08) {Motion of $D_1$};
  \end{scope}
\end{tikzpicture}
\caption{The pure braid on the left moves $D_1$ once counterclockwise around $D_2$, fixing the other disks.}
\label{fig:braid-disks}
\end{figure}

Let $q\colon\mathrm{rV}\to\Map(S)$ be the homomorphism obtained from the mapping class realization of Skipper and Wu~\cite[Theorem~3.24]{SW25} as in~\cite[Section~4, Figure~7]{FFLZ24}. A pure braid $\beta$ returns each disk $D_i$ to its original position, so $q(\iota_T(\beta))$ preserves $[K_T]$ (Figure~\ref{fig:braid-disks}). Capping the circles $\partial D_i$ turns the disk motion into the braid $\beta$ on $r$ marked points, with $\infty$ as the additional marked point at the outer boundary. This gives the usual surjective capping map on pure braids~\cite[Proposition~3.19 and Sections~9.2--9.3]{FarbMargalit12}
\begin{equation}
\label{eq:PB-to-PMap}
  \rho_{K_T}\circ q\circ\iota_T\colon
  \mathrm{PB}_r\twoheadrightarrow\PMap(\widehat K_T).
\end{equation}

\begin{lemma}[Pulling back surjectivity of restriction]
\label{lem:restriction-pullback}
Let $\psi\colon G\to H$ be a homomorphism that is injective on a subgroup $F\leq G$, and fix $n\geq2$. If restriction from $H$ to $\psi(F)$ is surjective on $\EHb^n$, then restriction from $G$ to $F$ is surjective on $\EHb^n$ as well. The same implication holds for $\Hb^n$, $\rHb^n$, and $\rEHb^n$.
\end{lemma}

\begin{proof}
Naturality of restriction gives
\[
  \res_F\circ\psi^*=(\psi|_F)^*\circ\res_{\psi(F)}.
\]
Since $\psi|_F$ is an isomorphism and pullback commutes with the comparison map and does not increase the seminorm, this identity gives the implication in all four cases.
\end{proof}

\begin{proof}[Proof of Theorem~\textup{\ref{thm:intro-braided}}]
Lift a free basis of $\widehat F$ to pure braids via \eqref{eq:PB-to-PMap}, and let $s\colon\widehat F\to\mathrm{bP}$ be the homomorphism determined by their images under $\iota_T$. Since $\rho_{K_T}\circ q\circ s$ is the inclusion of $\widehat F$ in $\PMap(\widehat K_T)$, the subgroup $F=s(\widehat F)$ is free of rank two and $q|_F\colon F\to q(F)$ is an isomorphism.

By Theorem~\ref{thm:mcg-lifts} applied to the lifts given by $q\circ s$, all four restrictions from $\Map(S)$ to $q(F)$ are surjective in every degree $n\geq2$. For every $\mathrm{bP}\leq G\leq\mathrm{rV}$, Lemma~\ref{lem:restriction-pullback} applied to $q|_G$ gives all four surjections from $G$ to the same $F$. In degree three, \eqref{eq:free-rank-two-dimension} gives $\dim_\R\rEHb^3(G)\geq2^{\aleph_0}$. Since $G$ is countable, the upper bound in Section~\ref{sec:abstract-coho} gives equality.
\end{proof}

The full mapping class group $\Map(S)$ in Theorem~\ref{thm:intro-plane} is uncountable, so the preceding upper bound for countable groups does not apply.

\begin{remark}[Second bounded cohomology of the intermediate groups]
\label{rem:braided-degree-two}
Since $\Hb^2(F)\cong\Hb^2(F_2)$ is infinite-dimensional \textup{(}Section~\textup{\ref{sec:abstract-coho})}, the surjection $\Hb^2(G)\twoheadrightarrow\Hb^2(F)$ in the proof of Theorem~\ref{thm:intro-braided} shows that $\Hb^2(G)$ is infinite-dimensional for every $\mathrm{bP}\leq G\leq\mathrm{rV}$.
Infinite-dimensionality in degree two also follows from the proof of Theorem~1.1 in~\cite[\S4.2]{FFLZ24}.
\end{remark}

No intermediate group $\mathrm{bP}\leq G\leq\mathrm{rV}$ is acylindrically hyperbolic. Indeed, if $G$ were acylindrically hyperbolic, its infinite normal subgroup $\mathrm{bP}$~\cite[Lemma~2.6]{FFLZ24} would contain two independent loxodromic elements for a non-elementary acylindrical action of $G$~\cite[Lemma~7.1 and Theorem~1.1]{Osi16}. A common refinement of their trees puts both elements in the same $\mathrm{PB}_r$, so the restricted action would make $\mathrm{PB}_r$ acylindrically hyperbolic. Its center contains the full twist of infinite order, contradicting~\cite[Corollary~7.2(a)]{Osi16}.

For $\mathrm{bV}$, Baik and Jang~\cite[Lemma~7.9]{BJ25} proved the same conclusion using centralizers. Kodama's linear divergence theorem~\cite[Theorem~1.1]{Kod23} implies that no asymptotic cone of $\mathrm{bV}$ has a cut-point, which also rules out acylindrical hyperbolicity by~\cite[p.~255]{PS17}.

\appendix
\section{Acylindrically hyperbolic quotients}
\label{sec:quotient-comparison}

Applying Lemma~\ref{lem:ah} to an acylindrically hyperbolic quotient and pulling back the bounded cohomology classes along the quotient map gives another way to obtain surjectivity of restriction to a free subgroup. We examine when this method applies, focusing on the groups in Theorems~\ref{thm:intro-plane} and~\ref{thm:intro-braided}.

\begin{corollary}[Surjectivity of restriction via a quotient]
\label{cor:quotient-pullback}
Let $q\colon G\twoheadrightarrow\overline G$ be a surjection onto an acylindrically hyperbolic group. For some subgroup $F<G$ with $F\cong F_2$, the restriction map $\res_F\colon\EHb^n(G)\to\EHb^n(F)$ is surjective for every $n\geq2$. In particular, $\dim_\R\rEHb^n(G)\geq2^{\aleph_0}$ for $n=2,3$.
\end{corollary}

\begin{proof}
Choose $L\cong F_2$ in $\overline G$ as in Lemma~\ref{lem:ah} and let $F\leq G$ be generated by lifts of a free basis of $L$. Freeness gives an isomorphism $q|_F\colon F\to L$, so Lemma~\ref{lem:restriction-pullback} applied to $q$ gives the asserted surjectivity for every $n\geq2$. For $n=2,3$, the induced surjection on reduced exact bounded cohomology and \eqref{eq:free-rank-two-dimension} give the dimension bound.
\end{proof}

\begin{example}[Filling in a Cantor set]
\label{ex:filling-cantor}
For a Cantor set $C$ contained in a disk in a closed orientable surface $S_g$ of genus $g\geq1$, Corollary~\ref{cor:quotient-pullback} applies to the surjection $\Map(S_g\setminus C)\twoheadrightarrow\Map(S_g)$ obtained by filling in $C$~\cite[proof of Theorem~2.3]{CC22}, since $\Map(S_g)$ is acylindrically hyperbolic~\cite[Section~8(a)]{Osi16}.
\end{example}

\Needspace{6\baselineskip}
For the plane minus a Cantor set, filling in $C$ gives the trivial group $\Map(\R^2)$.

\begin{proposition}[Absence of acylindrically hyperbolic quotients]
\label{prop:cantor-no-ah-quotient}
There is no surjective abstract group homomorphism from the full mapping class group $\Map(\R^2\setminus C)$ to an acylindrically hyperbolic group.
\end{proposition}

\begin{proof}
Suppose that the Polish group $P=\Map(\R^2\setminus C)$~\cite[Proposition~4.1]{AV20} surjects onto an acylindrically hyperbolic group $Q$ via $\phi$. Since $\phi(P)=Q$ contains a loxodromic element for a non-elementary acylindrical action of $Q$, Bogopolski and Corson~\cite[Theorem~A]{BC22} give an open normal subgroup $V\lhd P$ with finite image $\phi(V)$. Separability of $P$ makes $P/V$ countable, so the quotient map $P\to P/V$ factors through $\Map(\R^2)=1$ by Calegari and Chen~\cite[Corollary~2.2]{CC22}. Thus $V=P$ and $Q=\phi(V)$ is finite, a contradiction.
\end{proof}

The group $\mathrm{bP}$ has $F_2$ as an acylindrically hyperbolic quotient, so Corollary~\ref{cor:quotient-pullback} applies. Indeed, the refinements of a three-leaf tree $T$ are cofinal in the direct system of Section~\ref{sec:braided}. The maps retaining only the leftmost descendant strand of each leaf of $T$ respect expansion~\cite[proof of Lemma~4.4]{Zar18} and give the identity at $T$, so they induce a retraction $\mathrm{bP}\twoheadrightarrow\mathrm{PB}_3$ on the direct limit. Projection onto the first factor of $\mathrm{PB}_3\cong F_2\times\Z$~\cite[Lemma~4.2]{KMM15} gives the desired quotient.

For the groups $\mathrm{bF}$, $\mathrm{bV}$, and $\mathrm{rV}$ containing $\mathrm{bP}$, the following proposition lets us rule out acylindrically hyperbolic quotients by examining their quotients by $\mathrm{bP}$.

\begin{proposition}
\label{prop:braided-ah-quotients}
For $\mathrm{bF}\leq G\leq\mathrm{rV}$, the group $G$ has an acylindrically hyperbolic quotient if and only if $G/\mathrm{bP}$ has one.
\end{proposition}

\begin{proof}
Let $\phi\colon G\twoheadrightarrow Q$ be a surjection onto an acylindrically hyperbolic group. Since $\mathrm{bP}\lhd G$~\cite[Lemma~2.6]{FFLZ24}, we have $\phi(\mathrm{bP})\lhd Q$. If this image is infinite, it acts non-elementarily in any non-elementary acylindrical action of $Q$, so we may choose $p=[T,\beta,T]\in \mathrm{bP}$ with $\phi(p)$ loxodromic~\cite[Lemma~7.1 and Theorem~1.1]{Osi16}. In particular, $\phi(\mathrm{bF})$ is nonabelian, so $\phi$ is injective on the standard copy of Thompson's group $F$ by~\cite[Proposition~2.3]{Zar18}. Choose a standard dyadic interval $I$ in the interior of a leaf interval of $T$. The subgroup $F_I\cong F$ supported on $I$~\cite[Lemma~4.4]{CFP96} fixes every endpoint of the subdivision determined by $T$ and hence centralizes $p$~\cite[Proposition~2.5]{Zar18}. Thus the centralizer of $\phi(p)$ contains $\phi(F_I)\cong F$, which is not virtually cyclic~\cite[Theorem~4.1]{CFP96}, contradicting virtual cyclicity of the centralizer of a loxodromic element~\cite[Corollary~6.9]{Osi16}.

It follows that $\phi(\mathrm{bP})$ is finite, so $G/\mathrm{bP}$ surjects onto the acylindrically hyperbolic group $Q/\phi(\mathrm{bP})$~\cite[Lemma~1]{MO19}. The converse follows by composition with $G\twoheadrightarrow G/\mathrm{bP}$.
\end{proof}

\Needspace{5\baselineskip}
\begin{corollary}\label{cor:standard-braided-no-ah-quotients}
None of $\mathrm{bF}$, $\mathrm{bV}$, and $\mathrm{rV}$ has an acylindrically hyperbolic quotient.
\end{corollary}

\begin{proof}
By Corollary~\ref{cor:quotient-pullback}, every group with an acylindrically hyperbolic quotient has nonzero $\EHb^2$. The quotient $\mathrm{bF}/\mathrm{bP}$ is isomorphic to Thompson's group $F$, for which Ghys and Sergiescu observed that $\Hb^2(F)=0$~\cite[p.~228]{CFP96}. Both $\mathrm{bV}/\mathrm{bP}\cong V$ and $\mathrm{rV}/\mathrm{bP}$ are uniformly perfect~\cite[Lemma~2.7 and its proof]{FFLZ24}, so their homogeneous quasimorphisms vanish. Thus $\EHb^2$ vanishes on all three quotients, and Proposition~\ref{prop:braided-ah-quotients} gives the claim.
\end{proof}

\section*{Acknowledgment}
The author is partially supported by JSPS KAKENHI Grant Number JP24K16921.

\section*{Use of AI}
The author used AI tools from OpenAI (ChatGPT and Codex) and, to a lesser extent, from Anthropic (Claude and Claude Code). These tools were used to explore and develop mathematical ideas and arguments. They were also used to search the literature, check references, and draft, translate, and revise the manuscript. The author reviewed and refined the mathematical arguments and the exposition. The author takes full responsibility for the final manuscript.

\FloatBarrier

\end{document}